\documentclass[a4paper,11pt,twoside,onecolumn]{article}
\usepackage{fix-cm}
\usepackage[utf8]{inputenc}
\usepackage{amsmath,amssymb,amsfonts,amsthm,mathrsfs}
\usepackage{mathtools}
\usepackage[a4paper,left=2.5cm,right=2.5cm,top=2.85cm,bottom=2.85cm,headheight=15pt]{geometry}
\usepackage{needspace}
\usepackage{fancyhdr}
\usepackage{titlesec}
\usepackage{setspace}
\usepackage{indentfirst}
\usepackage[runin]{abstract}

\abslabeldelim{\hspace{0.5em}}
\AtBeginDocument{%
  \setlength{\absparindent}{0pt}%
  \setlength{\absparsep}{0pt plus 1pt}}
\usepackage[numbers,sort]{natbib}
\usepackage{enumitem}
\setlist[enumerate]{label=\textup{(\arabic*)},itemsep=0pt,partopsep=0pt,parsep=0pt,topsep=2pt}
\setlist[itemize,1]{itemsep=1pt,partopsep=0pt,parsep=0pt,topsep=4pt}
\usepackage{microtype}
\usepackage{xcolor}
\definecolor{linkblue}{HTML}{184F83}
\usepackage[hyperfootnotes=false,colorlinks=true,allcolors=linkblue]{hyperref}

\AtBeginDocument{%
  \setlength{\abovedisplayskip}{7pt plus 2pt minus 2pt}%
  \setlength{\belowdisplayskip}{7pt plus 2pt minus 2pt}%
  \setlength{\abovedisplayshortskip}{1pt plus 2pt}%
  \setlength{\belowdisplayshortskip}{4pt plus 2pt minus 1pt}}
\allowdisplaybreaks[2]
\makeatletter
\renewcommand{\@maketitle}{%
  \begingroup
    \centering
    \setlength{\parskip}{0pt}%
    \vspace*{6pt}%
    {\normalfont\fontsize{16}{20}\selectfont\bfseries\@title\par}%
    \vskip 11pt
    {\large\@author\par}%
  \endgroup
  \vskip 9pt}
\renewcommand{\@seccntformat}[1]{\csname the#1\endcsname\hspace{0.65em}}
\renewcommand{\section}{\@startsection{section}{1}{0mm}
{-\baselineskip}{0.5\baselineskip}{\normalfont\fontsize{14}{17}\selectfont\bfseries\raggedright}}
\renewcommand{\subsection}{\@startsection{subsection}{2}{0mm}
{-\baselineskip}{0.5\baselineskip}{\normalfont\fontsize{12}{14.5}\selectfont\bfseries\raggedright}}
\renewcommand{\subsubsection}{\@startsection{subsubsection}{3}{0mm}
{-3.25ex plus -1ex minus -.2ex}{1.5ex plus .2ex}
{\normalfont\fontsize{12}{14.5}\selectfont\bfseries\raggedright}}
\renewcommand{\paragraph}{\@startsection{paragraph}{4}{0mm}
{3.25ex plus 1ex minus .2ex}{-1em}
{\normalfont\fontsize{12}{14.5}\selectfont\bfseries}}
\renewcommand{\subparagraph}{\@startsection{subparagraph}{5}{0mm}
{3.25ex plus 1ex minus .2ex}{-1em}
{\normalfont\fontsize{12}{14.5}\selectfont\bfseries}}
\newcommand{\footnoteONLYtext}[1]{%
  \begingroup
    \renewcommand{\thefootnote}{}%
    \renewcommand{\@makefntext}[1]{\noindent##1}%
    \footnotetext{#1}%
  \endgroup}
\makeatother
\numberwithin{equation}{section}
\newcommand{\keywords}[1]{\textit{Keywords}: #1}
\newcommand{\msc}[1]{\textit{2020 Mathematics Subject Classification}: #1}
\AddToHook{env/theorem/before}{\Needspace{6\baselineskip}}
\AddToHook{env/proposition/before}{\Needspace{5\baselineskip}}
\theoremstyle{plain}
\newtheorem{theorem}{Theorem}

\newtheorem{proposition}{Proposition}[section]
\newtheorem{sectiontheorem}[proposition]{Theorem}
\newtheorem{lemma}[proposition]{Lemma}
\newtheorem{fact}[proposition]{Fact}
\newtheorem{corollary}[proposition]{Corollary}
\theoremstyle{definition}
\newtheorem{definition}[proposition]{Definition}
\theoremstyle{remark}

\newtheorem*{remark*}{Remark}

\newcommand{\eps}{\varepsilon}
\newcommand{\supp}{\operatorname{supp}}
\newcommand{\dist}{\operatorname{dist}}
\newcommand{\one}{\mathbf{1}}
\newcommand{\Pp}{\mathbb{P}}
\newcommand{\Mf}{\mathcal{M}_f}

\title{Stochastic stability of singular physical measures\\
for unimodal maps}
\author{Haoyang Ji}
\date{}
\hypersetup{pdftitle={Stochastic stability of singular physical measures for unimodal maps},pdfauthor={Haoyang Ji}}

\begin{document}
\maketitle

\begin{abstract}%
We study random perturbations of a class of $S$-unimodal maps with a
recurrent critical point $c$ and a unique singular physical measure $\mu$
supported on a uniformly expanding subset of $\omega(c)\setminus\{c\}$.
We prove stochastic stability under additive noise, in the sense
that the unique stationary measure converges
weakly to $\mu$ as the noise amplitude tends to zero.
To do this, we introduce the notion of truncated random free energy and
use it to show that every zero-noise limit of the stationary measures is
supported on $\omega(c)$.
We also construct examples for which the support of the physical measure
is either a repelling periodic orbit of any prescribed period or a
minimal uniquely ergodic uniformly expanding Cantor set.

\end{abstract}

\footnoteONLYtext{Date: \today}
\footnoteONLYtext{\msc{37E05, 37H30, 37C40}}
\footnoteONLYtext{\keywords{Stochastic stability; unimodal maps;
singular physical measures; free energy}}
\footnoteONLYtext{H. Ji was supported by NSFC Grant No.12301103.}

\section{Introduction}

One of the main problems in the theory of dynamical systems is to describe
the asymptotic behaviour of typical orbits. A closely related problem is
to determine whether the statistical behaviour of these orbits persists
under small random perturbations. This leads to the notion of
\emph{stochastic stability}.

In this paper we consider additive random perturbations of unimodal maps
$f$. At each iteration, $f$ is replaced by $f_t=f+t$, where $t$ is chosen
independently according to a probability distribution $\theta_\eps$ on
$[-\eps,\eps]$. Assume that $f$ has a unique physical measure $\mu$
and that the perturbed system admits
a unique stationary probability measure $\mu_\eps$. Stochastic stability
means that $\mu_\eps\to\mu$ weakly as $\eps\to0$.
In their 2014 ICM survey, Shen and van Strien~\cite{ShenVanStrien2014}
asked whether a smooth interval map can have a stochastically unstable physical
measure.

Hofbauer and Keller~\cite{HK1990} constructed quadratic maps
$f$ with a repelling fixed point $p$ such that
$\frac1n\sum_{j=0}^{n-1}\delta_{f^j(x)}\to\delta_p$
weakly as $n\to\infty$ for Lebesgue almost every $x$.
Motivated by these examples, we study a class of $S$-unimodal maps with
a recurrent critical point $c$ and a very singular physical measure $\mu$.
Its basin has full Lebesgue measure, while its support $K$ is contained
in $\omega(c)\setminus\{c\}$.
Although $f$ is uniformly expanding on the support of $\mu$, we prove
in Theorem~\ref{thm:main} that $\mu$ is stochastically stable under
additive random perturbations satisfying \eqref{eq:noise}.
In Theorem~\ref{thm:examples}, we construct
examples for which $K$ is either a repelling periodic orbit of any
prescribed period or a minimal uniquely ergodic uniformly expanding
Cantor set.

Stochastic stability has been studied extensively for uniformly expanding
and uniformly hyperbolic systems~\cite{BaladiYoung1993,BKL2002,CowiesonYoung2005,Kifer1986Expanding,Young1986}
and subsequently for various classes of non-uniformly hyperbolic
systems~\cite{AlvesAraujo2003,AAV2007,AlvesVilarinho2013,BV2006}.
In dimension one, we refer to \cite{BlankKeller1997,Keller1982} for
piecewise expanding maps and \cite{BY1992,KatokKifer1986,Tsujii1993}
for unimodal maps satisfying a Misiurewicz or Benedicks--Carleson type
condition. Baladi and Viana~\cite{BaladiViana1996} established
\emph{strong stochastic stability}, namely convergence of the stationary
densities in $L^1$, for a class of unimodal maps satisfying a
Benedicks--Carleson type condition. This result was extended by
Shen~\cite{Shen2013} to multimodal maps satisfying the summability
condition of exponent one. For related results on contracting Lorenz
maps, see \cite{Ji2026Lorenz,Metzger2000}.

Much less is known when the physical measure is singular. Using Tsujii's
entropy method~\cite{Tsujii1993}, Li and Wang~\cite{LW2013} proved
stochastic stability for unimodal maps with a wild attractor. A similar
result for infinitely renormalizable contracting Lorenz maps with
\emph{a priori bounds} was obtained by Wang and the author~\cite{JiWang2026}.
In both cases, the physical measure is supported on a Cantor attractor
and has zero Lyapunov exponent. However, in our setting, the Lyapunov exponent
of the physical measure $\mu$ is strictly positive, although the upper
Lyapunov exponent vanishes at Lebesgue almost every point by~\cite{Keller1990,dMvS1993}.

Our proof strategy differs from that of Li and Wang~\cite{LW2013}.
They used the real bounds established by Li and Shen~\cite{LiShen2008,LiShen2016}
to verify the slow recurrence condition required in Tsujii's entropy method.
For the maps in Theorem~\ref{thm:main}, this condition necessarily fails.
Indeed, if it holds, the argument in the proof of \cite[Corollary~1]{LW2013}
implies that the Lyapunov exponent at the critical value is positive.
Thus $f$ satisfies the Collet--Eckmann condition and hence admits an absolutely continuous
invariant probability measure (acip for short) by \cite{BRSS2008}, contrary to
assumption~\textup{(2)}.

To prove stochastic stability, let $\nu$ be any weak limit of $\mu_\eps$
along a sequence $\eps\to0$. Every such zero-noise limit is $f$-invariant.
Since $\omega(c)$ supports a unique invariant probability measure $\mu$,
the main difficulty is to show that $\nu$ gives no mass to $I\setminus\omega(c)$.

For an $f$-invariant Borel probability measure $\rho$ on $I$, we set
$G(\rho)=\int_I\log|Df|\,d\rho-h_\rho(f)$.
Thus $G(\rho)$ is the negative of the {\it free energy} defined by Dobbs and
Todd~\cite{DT2023} for the geometric potential $-\log|Df|$.
By Ledrappier's theorem~\cite[Theorem~3]{Led1981}, an ergodic measure
$\rho$ with positive entropy satisfies $G(\rho)=0$ if and only if it is an acip.
Under the hypotheses of Theorem~\ref{thm:main}, we show that $G(\rho)>0$
for every nonzero finite $f$-invariant measure $\rho$ (Lemma~\ref{lem:positive}).
In particular, $G(\mu)>0$. Our strategy is to show that
\[
 G(\nu|_{I\setminus\omega(c)})=0.
\]
Since $\nu|_{I\setminus\omega(c)}$ is $f$-invariant, this implies that
$\nu$ is supported on $\omega(c)$ and hence $\nu=\mu$.

To this end, we consider inducing schemes on a set $Y$ at a positive
distance from $\omega(c)$. For the random systems, let $R_\eps$
denote the first return time to $Y$ and $F^{R_\eps}$ the corresponding
first return map of the associated skew product $F$. When $\mu_\eps(Y)>0$,
denote the induced probability measure by $\Pp_\eps$.

Fix an integer $L\geq1$. We partition each set $\{R_\eps=n\}$,
$1\leq n\leq L$, according to the itinerary before return and take
$\{L<R_\eps<\infty\}$ as a single partition element. Denoting the
resulting finite partition by $\mathcal P_{\eps,L}$, we define the
\emph{truncated random free energy} by
\[
 G_{\eps,L}(Y)=\mu_\eps(Y)\Bigl[
 \int_{\{R_\eps\leq L\}}\log|Df_{\mathbf t}^{\,R_\eps}(x)|\,d\Pp_\eps
 -h_{\Pp_\eps}(F^{R_\eps},\mathcal P_{\eps,L})\Bigr].
\]
The key step and the most technical part of the proof is to obtain
a quantitative upper bound for $G_{\eps,L}(Y)$ in terms of the frequency
of visits to a neighbourhood $U$ of $c$ during those longer returns
(Proposition~\ref{prop:return}).
We combine a binding argument with transfer operator
estimates to control the weighted distribution of the return point
(Proposition~\ref{prop:long}).
We then derive a lower bound for the
entropy term by applying Jensen's inequality to the resulting estimates
for successive returns (Lemmas~\ref{lem:branch-domination} and~\ref{lem:short}).
Finally, passing to the zero-noise limit, letting $L\to\infty$ and then
enlarging $Y$ gives the desired identity.

\subsection{Preliminaries}

Let $I=[0,1]$, $\mathbb N=\{1,2,\ldots\}$ and $\mathbb N_0=\mathbb N\cup\{0\}$.
We use the following conventions throughout.
\begin{itemize}
\item We write $d(x,y)=|x-y|$ and $B(x,r)=(x-r,x+r)$. For nonempty sets
$A,B\subset\mathbb R$, let $\dist(A,B)=\inf\{d(x,y):x\in A,\ y\in B\}$
and $\dist(x,A)=\dist(\{x\},A)$.
\item For a Borel measure $\lambda$ and a Borel set $A$, write $\lambda|_A$ for its restriction to $A$.
If $0<\lambda(A)<\infty$,
write $\hat\lambda_A=\lambda|_A/\lambda(A)$ for its normalized restriction to $A$.
\item For a Borel set $A\subset\mathbb R$, write $|A|=\operatorname{Leb}(A)$.
If $0<|A|<\infty$, the normalized Lebesgue measure on $A$ is
$m_A=\widehat{\operatorname{Leb}}_A=\operatorname{Leb}|_A/|A|$.
\item We denote the indicator function of a set $A$ by $\one_A$.
For a measurable function $h$ on $I$ or $\mathbb R$, we write
$\|h\|_1=\int |h(x)|\,dx$ and $\|h\|_\infty=\operatorname*{ess\,sup}_x|h(x)|$.
\end{itemize}

A $C^1$ map $f:I\to I$ is called \emph{unimodal}
if there is a unique $c\in\operatorname{int}I$ such that $Df(c)=0$,
with $Df>0$ on $[0,c)$ and $Df<0$ on $(c,1]$.
Write $v=f(c)$ for the critical value.

\begin{definition}
Let $\mathscr U$ denote the set of unimodal maps $f:I\to I$ with
the following properties:
\begin{enumerate}
\item $f$ is $C^3$ outside $c$;
\item all periodic points are hyperbolic repelling;
\item the critical point $c$ is \emph{non-flat}, that is,
there exist $C^3$ local diffeomorphisms $\phi_c$ and $\psi_v$, defined
near $c$ and $v$, respectively, with $\phi_c(c)=\psi_v(v)=0$,
and a real number $\ell>1$, called the \emph{order} of $c$, such that
\begin{equation}\label{eq:nonflat}
 |\psi_v(f(x))|=|\phi_c(x)|^\ell \ \text{for }x\text{ near }c;
\end{equation}
\item $f$ has negative Schwarzian derivative:
$Sf:=\frac{D^3f}{Df}-\frac32\bigl(\frac{D^2f}{Df}\bigr)^2<0$
on $I\setminus\{c\}$.
\end{enumerate}
In this paper, we refer to the maps in $\mathscr U$ as \emph{$S$-unimodal maps}.
\end{definition}

Let $P=\omega(c)$ be the $\omega$-limit set of $c$. We call $c$ \emph{recurrent} if $c\in P$.

For a compact forward invariant set $K\subset I$, denote by $\Mf(K)$
the set of $f$-invariant Borel probability measures supported on $K$.
An invariant probability measure $\mu$ is called a \emph{physical measure} if its \emph{basin}
\[
 B(\mu)=\biggl\{x\in I:
 \frac1n\sum_{j=0}^{n-1}\delta_{f^j(x)}\to\mu
 \text{ weakly as }n\to\infty\biggr\}
\]
has positive Lebesgue measure.

A compact forward invariant set $K\subset I$ is called \emph{uniformly expanding}
if there exist $C>0$ and $\Lambda>1$ such that
\[
 |Df^n(x)|\geq C\Lambda^n \mbox{ for all } x\in K,\ n\geq1.
\]

\subsection{Random perturbations}

For the random perturbations, let $f\in\mathscr U$ satisfy $f(I)\subset\operatorname{int}I$
and put $\eps_0=\dist(f(I),\partial I)$. Then $f_t=f+t$ maps $I$ into itself for $|t|\leq\eps_0$.
For each $0<\eps\leq\eps_0$, let $\theta_\eps$ be an absolutely continuous
probability measure on $\mathbb R$ with density $h_\eps$. Assume that
\begin{equation}\label{eq:noise}
 0\in\supp\theta_\eps\subset[-\eps,\eps],\ 
 \|h_\eps\|_\infty\leq\frac{L_0}{2\eps},
\end{equation}
where $L_0\geq1$ is independent of $\eps$.
Let $\Omega_\eps=[-\eps,\eps]^{\mathbb N}$ and equip it with the product measure $\theta_\eps^{\mathbb N}$.
For $\mathbf t=(t_1,t_2,\ldots)\in\Omega_\eps$
and $n\geq1$, write
\[
 f_{\mathbf t}^{\,n}=f_{t_n}\circ\cdots\circ f_{t_1}, \ f_{\mathbf t}^{\,0}(x)=x.
\]
We call $(f_{\mathbf t}^{\,n}(x))_{n\geq0}$ the \emph{$\eps$-random orbit} of $x$.
Define the skew product $F$ on $I\times\Omega_\eps$ by
\[
 F(x,\mathbf t)=(f_{t_1}(x),\sigma\mathbf t),
\]
where $\sigma\mathbf t=(t_2,t_3,\ldots)$ is the left shift.

Let $\nu$ be a finite Borel measure on $I$ and $\varphi$ a bounded Borel
function on $I$. For a Borel set $A\subset I$ and $x\in I$, define the
averaged pushforward $T_\eps$ and the averaged Koopman operator $\mathcal U_\eps$ by
\[
 T_\eps\nu(A)=\int_{-\eps}^{\eps}\nu(f_t^{-1}(A))\,d\theta_\eps,\ 
 \mathcal U_\eps\varphi(x)=\int_{-\eps}^{\eps}\varphi(f_t(x))\,d\theta_\eps.
\]
By Fubini's theorem,
$\int_I\varphi\,d(T_\eps\nu)=\int_I\mathcal U_\eps\varphi\,d\nu$.

A probability measure $\mu_\eps$ on $I$ is called \emph{stationary} if
\begin{equation}\label{eq:stationarity}
 T_\eps\mu_\eps=\mu_\eps.
\end{equation}
Equivalently, $\mu_\eps\times\theta_\eps^{\mathbb N}$ is $F$-invariant
by \cite[Lemma~2.3]{Kifer1986}.
The \emph{basin} of $\mu_\eps$ is defined by
\[
 B(\mu_\eps)=\biggl\{(x,\mathbf t)\in I\times\Omega_\eps:
 \frac1n\sum_{j=0}^{n-1}\delta_{f_{\mathbf t}^{\,j}(x)}\to\mu_\eps
 \text{ weakly as }n\to\infty\biggr\}.
\]

Since $f$ is continuous, $\mathcal U_\eps$ maps $C(I)$ into $C(I)$.
The existence of a stationary probability measure then follows from
the compactness of $I$, see \cite[Lemma~2.2]{Kifer1986}.
Benedicks and Young~\cite[pp.~14, 24]{BY1992} proved uniqueness for certain
quadratic maps assuming that the noise density is bounded away from zero
on $(-\eps,\eps)$. We give a proof of uniqueness under \eqref{eq:noise}
in Subsection~\ref{sec:stationary}.

\begin{proposition}\label{prop:stationary}
For each $0<\eps\leq\eps_0$, there is a unique stationary probability
measure $\mu_\eps$. It is absolutely continuous with density
$\rho_\eps=d\mu_\eps/dx$ satisfying $\|\rho_\eps\|_\infty\leq L_0/(2\eps)$.
Moreover, $\mu_\eps\times\theta_\eps^{\mathbb N}$ is ergodic under $F$
and $B(\mu_\eps)$ has full $\operatorname{Leb}\times\theta_\eps^{\mathbb N}$-measure.
\end{proposition}

\begin{definition}[Stochastic stability]
Suppose that $f$ has a unique physical measure $\mu$. We say that $f$ is
\emph{stochastically stable} with respect to $\{\theta_\eps\}_{0<\eps\leq\eps_0}$
if the stationary measures $\mu_\eps$ converge weakly to $\mu$ as $\eps\to0$.
\end{definition}

The main theorem of this article is the following.

\begin{theorem}\label{thm:main}
Let $f\in\mathscr U$ satisfy $f(I)\subset\operatorname{int}I$.
Suppose that:
\begin{enumerate}
 \item $c$ is recurrent;
 \item $f$ has no acip on $I$;
 \item $\Mf(P)=\{\mu\}$ for a probability measure $\mu$;
 \item $c\notin\supp\mu$.
\end{enumerate}
Then $K=\supp\mu$ is uniformly expanding and $\mu$ is the unique physical
measure of $f$. Its basin has full Lebesgue measure. Moreover, $f$ is stochastically stable
with respect to every family $\{\theta_\eps\}_{0<\eps\leq\eps_0}$ satisfying
\eqref{eq:noise}.
\end{theorem}

Since $c\in P\setminus K$, the postcritical set properly contains
$K$. The restriction $f|_K$ is uniquely ergodic by \textup{(3)}
and minimal by Lemma~\ref{lem:support}.

For each $\ell>1$, consider the one-parameter unimodal family
\[
 f_\lambda(x)=\lambda(1-|1-2x|^\ell),\ x\in I,\ 0<\lambda\leq1.
\]
It is a full family in the sense of \cite[Chapter~II]{dMvS1993}.

\begin{theorem}\label{thm:examples}
For every $\ell>1$, there exist maps $f_\lambda\in\mathscr U$ satisfying
conditions \textup{(1)--(4)} of Theorem~\ref{thm:main} with each of the
following types of support $K=\supp\mu$.
\begin{enumerate}
 \item A repelling periodic orbit of any prescribed least period $q\geq1$.
 \item A minimal uniquely ergodic uniformly expanding Cantor set.
\end{enumerate}
\end{theorem}

For $\ell=2$, we have $f_\lambda(x)=4\lambda x(1-x)$.
In this case the parameters in Theorem~\ref{thm:examples} form a set of
Lebesgue measure zero by Lyubich's regular or stochastic theorem~\cite{Lyubich2002}.

This paper is organized as follows.
In Section~\ref{sec:measures} we prove Proposition~\ref{prop:stationary}
and reduce the proof of Theorem~\ref{thm:main} to the free energy
estimate in Proposition~\ref{prop:localgap}.
Section~\ref{sec:dynamics} establishes a transfer operator estimate
for the first free return to a neighbourhood $U$ of $c$.
In Section~\ref{sec:return} we use this estimate to control the weighted
distribution of the first return point in $Y$.
In Section~\ref{sec:limit} we estimate the truncated random free energy
and prove Proposition~\ref{prop:localgap}.
Finally, Section~\ref{sec:HK} is devoted to the proof of
Theorem~\ref{thm:examples}.

\section{Physical measure and stochastic stability}\label{sec:measures}

Throughout Sections~\ref{sec:measures}--\ref{sec:limit}, we assume
\textup{(1)--(4)} of Theorem~\ref{thm:main}, except in
Subsection~\ref{sec:stationary}.
Let $\mu$ be the unique $f$-invariant probability measure on $P=\omega(c)$ and
let $K=\supp\mu$.

\subsection{Physical measure}\label{sec:physical-measure}

Write $\psi(x)=\log|Df(x)|$, with $\psi(c)=-\infty$.
It is well known that $\psi$ is integrable with respect to every $\nu\in\Mf(I)$,
see Przytycki~\cite[Theorem~B]{Przytycki1993} and the $C^1$ version in
Rivera-Letelier~\cite[Proposition~A.1]{RiveraLetelier2020}.

\begin{lemma}\label{lem:support}
The set $K=\supp\mu$ is minimal and uniformly expanding. Moreover,
$|I\setminus B(\mu)|=0$.
\end{lemma}

\begin{proof}
By hypothesis~\textup{(3)}, $f|_P$ is uniquely ergodic.
It follows from \cite[Proposition~6.2.1]{VianaOliveira2016} that
$K=\supp\mu$ is minimal.
Since $c\notin K$ and all periodic points are hyperbolic repelling,
Ma\~n\'e's theorem \cite{Mane1985} gives $C>0$ and $\Lambda>1$ such that
\begin{equation}\label{eq:Kexpansion}
 |Df^n(x)|\geq C\Lambda^n \mbox{ for all } x\in K,\ n\geq1.
\end{equation}
In particular, $\int_I\psi\,d\mu\geq\log\Lambda>0$.

For each $\delta>0$, let
\[
 \mathcal E_\delta=\left\{x\in I:\limsup_{n\to\infty}\frac{1}{n}
 \#\{0\leq j<n:\dist(f^j(x),P)\geq\delta\}>0\right\}.
\]
Since $\mathcal E_\delta$ is $f$-invariant and $f$ is ergodic with respect to
Lebesgue measure~\cite[Chapter~V, Theorem~1.2]{dMvS1993}, we have
$|\mathcal E_\delta|=0$ or $|\mathcal E_\delta|=1$.
If $|\mathcal E_\delta|=1$, then $f$ has an acip by \cite[Proposition~2]{BSS2006},
contrary to hypothesis~\textup{(2)}. Thus $|\mathcal E_\delta|=0$ for every $\delta>0$.
Since $\mathcal E_\delta\subseteq\mathcal E_{1/m}$ whenever $1/m<\delta$, we have
\[
 \bigcup_{\delta>0}\mathcal E_\delta=\bigcup_{m=1}^{\infty}\mathcal E_{1/m}
 \ \Longrightarrow\ \left|\bigcup_{\delta>0}\mathcal E_\delta\right|=0.
\]
Hence for Lebesgue a.e.\ $x\in I$ and every $\delta>0$,
\[
 \lim_{n\to\infty}\frac{1}{n}
 \#\{0\leq j<n:\dist(f^j(x),P)<\delta\}=1.
\]
For each such $x$, every weak accumulation point of
$\nu_n(x)=n^{-1}\sum_{j=0}^{n-1}\delta_{f^j(x)}$
is an $f$-invariant probability measure supported on $P$ and hence
equals $\mu$ by hypothesis \textup{(3)}. By weak compactness, $\nu_n(x)\to\mu$ weakly
for Lebesgue a.e.\ $x\in I$. Hence $|I\setminus B(\mu)|=0$.
\end{proof}

Recall that for $\nu\in\Mf(I)$,
\begin{equation}\label{eq:gap}
 G(\nu)=\int_I\psi\,d\nu-h_\nu(f),
\end{equation}
where $h_\nu(f)$ is the measure-theoretic entropy of $f$ with respect to $\nu$.
For a nonzero finite $f$-invariant Borel
measure $\nu$ on $I$, set $G(\nu)=\nu(I)G(\nu/\nu(I))$. Set $G(0)=0$.

\begin{lemma}\label{lem:positive}
For every nonzero finite $f$-invariant Borel measure $\nu$ on $I$, we have $G(\nu)>0$.
\end{lemma}

\begin{proof}
It suffices to consider $\nu\in\Mf(I)$. First suppose that $\nu$ is ergodic.
Since all periodic points are hyperbolic repelling, Przytycki's
theorem~\cite[Theorem~B]{Przytycki1993} and Ruelle's inequality give
\[
 0\leq h_\nu(f)\leq\int_I\psi\,d\nu.
\]
Thus $G(\nu)\geq0$. Suppose that $G(\nu)=0$, so that
$h_\nu(f)=\int_I\psi\,d\nu$.

If $h_\nu(f)>0$, Ledrappier's entropy formula~\cite[Theorem~3]{Led1981}
gives $\nu\ll dx$, contradicting hypothesis~\textup{(2)}.

If $h_\nu(f)=0$, Birkhoff's ergodic theorem gives
\[
 \lim_{n\to\infty}\frac1n\log|Df^n(x)|=\int_I\psi\,d\nu=0
 \ \text{for }\nu\text{-a.e. }x.
\]
By Li and Wang~\cite[Lemma~4.2]{LW2013}, $\supp\nu\subset P$, so
hypothesis~\textup{(3)} gives $\nu=\mu$. But \eqref{eq:Kexpansion} gives
$\int_I\psi\,d\mu\geq\log\Lambda>0$, a contradiction.
Thus $G(\nu)>0$ for every ergodic $\nu\in\Mf(I)$.

For an arbitrary $\nu\in\Mf(I)$, let $\nu=\int\rho\,d\lambda_\nu(\rho)$
be its ergodic decomposition.
By \cite[Theorem~8.4(ii)]{Walters1982},
$h_\nu(f)=\int h_\rho(f)\,d\lambda_\nu(\rho)$.
Since $\psi\in L^1(\nu)$, \eqref{eq:gap} gives
\[
 G(\nu)=\int\!\left(\int_I\psi\,d\rho-h_\rho(f)\right)d\lambda_\nu(\rho)
 =\int G(\rho)\,d\lambda_\nu(\rho)>0.
\]
\end{proof}

\begin{lemma}\label{lem:additivity}
For any two finite $f$-invariant Borel measures $\nu_1,\nu_2$ on $I$,
\[
 G(\nu_1+\nu_2)=G(\nu_1)+G(\nu_2).
\]
\end{lemma}

\begin{proof}
This follows from the additivity of the free energy for
$-\psi$~\cite[Section~1.4]{DT2023}.
\end{proof}

\subsection{Uniqueness of stationary measure}\label{sec:stationary}

\begin{proof}[Proof of Proposition~\ref{prop:stationary}]
Fix $0<\eps\leq\eps_0$. For every bounded Borel function $\varphi$ on $I$,
the change of variables $y=f(x)+t$ gives
$\mathcal U_\eps\varphi(x)=\int_I\varphi(y)h_\eps(y-f(x))\,dy$. Then
\[
 |\mathcal U_\eps\varphi(x)-\mathcal U_\eps\varphi(x')|
 \leq\|\varphi\|_\infty\int_{\mathbb R}
 |h_\eps(y-f(x))-h_\eps(y-f(x'))|\,dy
\]
and hence $\mathcal U_\eps\varphi$ is continuous. Thus $\mathcal U_\eps$ has the
\emph{strong Feller property}.

Let $\mu_\eps$ be any stationary probability measure.
For any Borel set $A\subset I$, \eqref{eq:noise} gives
\[
 \begin{aligned}
 \mu_\eps(A)&=T_\eps\mu_\eps(A)=\int_I\mathcal U_\eps\one_A(x)\,d\mu_\eps(x)\\
 &=\int_I\int_A h_\eps(y-f(x))\,dy\,d\mu_\eps(x)
 \leq\frac{L_0}{2\eps}|A|.
 \end{aligned}
\]
Thus $\mu_\eps$ is absolutely continuous with density bounded by $L_0/(2\eps)$.
In particular, $S=\supp\mu_\eps$ has positive Lebesgue measure.
Since $\mu_\eps$ is stationary and $0\in\supp\theta_\eps$, we have $f(S)\subset S$.
By Ma\~n\'e's theorem~\cite{Mane1985}, for every neighbourhood $U$ of $c$,
Lebesgue almost every $x\in I$ has an iterate in $U$. Since $f(S)\subset S$
and $|S|>0$, we have $S\cap U\ne\varnothing$ for every such $U$.
Since $S$ is closed, we have $c\in S$.

If uniqueness failed, there would exist two mutually singular stationary
probability measures by \cite[Remark~1.8]{Hairer2021}.
Since $\mathcal U_\eps$ has the strong Feller property, their supports
would be disjoint by \cite[Proposition~2.6]{Hairer2021}, contradicting
the fact that both contain $c$.

By uniqueness, $\mu_\eps\times\theta_\eps^{\mathbb N}$ is ergodic
under $F$~\cite[Proposition~2.1 and Theorem~2.1]{Kifer1986}.
$B(\mu_\eps)$ has full $\operatorname{Leb}\times\theta_\eps^{\mathbb N}$-measure
by the same argument as in \cite[Section~3.1]{Shen2013} and
\cite[proof of the Main Theorem, part~(1)]{Ji2026Lorenz}.
\end{proof}

\subsection{Key estimate and stochastic stability}\label{sec:key-estimate}

Let $(\eps_k)_{k \geq 1}$ be any sequence of positive numbers tending to zero.
By weak compactness, after passing to a subsequence we may assume that
$\mu_{\eps_k}\to\nu$ weakly. Since $f_t\to f$ uniformly as $t\to0$, we have
$T_{\eps_k}\mu_{\eps_k}\to f_*\nu$ weakly. Hence $f_*\nu=\nu$ by
\eqref{eq:stationarity}.

Choose $r_0>0$ sufficiently small, as will be specified in
Section~\ref{sec:dynamics}, and let $U=B(c,r_0)\Subset I$ with
\begin{equation}\label{eq:U}
 \overline U\cap K=\varnothing,\ 
 f(\overline U)\cap\overline U=\varnothing.
\end{equation}
We also require $\nu(\partial U)=0$, which is possible since $\nu$ has at most
countably many atoms.
In what follows, $Y$ denotes a finite union of nondegenerate compact intervals
in $I$ satisfying
\begin{equation}\label{eq:Y}
 \dist(Y,P\cup\overline U)>0.
\end{equation}
Let $S_Y=\bigcup_{n\geq0}f^{-n}(Y)$ be the entry region.
Since $f^{-1}(S_Y)\subset S_Y$ and $\nu$ is $f$-invariant, we have
$f^{-1}(S_Y)=S_Y$ modulo $\nu$. Hence $\nu|_{S_Y}$ is $f$-invariant.

Set $\Phi(0)=0$ and
\[
 \Phi(q)=q\left(1+\log\left(1+\frac{1}{q}\right)\right)\ \text{for }q>0.
\]

\begin{proposition}[Key estimate]\label{prop:localgap}
There exists a constant $c_U>0$, depending only on $f$, $L_0$ and $U$, such that
for every $Y$ satisfying \eqref{eq:Y} with $\nu(\partial Y)=0$, we have
\begin{equation}\label{eq:localgap}
 G(\nu|_{S_Y})\leq c_U\Phi\bigl(\nu(U\setminus S_Y)\bigr).
\end{equation}
\end{proposition}

We deduce Theorem~\ref{thm:main} from Proposition~\ref{prop:localgap},
whose proof will be given in Section~\ref{sec:limit}.

\begin{proof}[Proof of Theorem~\ref{thm:main}]
By Proposition~\ref{prop:stationary} and Lemma~\ref{lem:support}, it remains
to show that every weak accumulation point $\nu$ of the stationary measures
$\mu_\eps$ as $\eps\to0$ equals $\mu$.
We shall use Proposition~\ref{prop:localgap} to show that $G(\nu|_{I\setminus P})=0$.

Let $O=\operatorname{int}I\setminus(P\cup\overline U)$.
Since $\nu$ has at most countably many atoms, we can choose a countable
dense subset of $O$ containing no atoms of $\nu$. Enumerate all nondegenerate
closed intervals contained in $O$ with endpoints in this subset as
$[a_i,b_i]$, $i\geq1$. Put
\[
 Y_j=\bigcup_{i=1}^j[a_i,b_i].
\]
Then each $Y_j$ satisfies \eqref{eq:Y}, $\nu(\partial Y_j)=0$ and
$Y_j\uparrow O$ as $j\to\infty$.

Write $S_j=S_{Y_j}$. Then $S_j\cap P=\varnothing$ and
\[
 \bigcup_j S_j=\bigcup_{n\geq0}f^{-n}(O).
\]
Since $f(I)\subset\operatorname{int}I$, we have $\nu(\partial I)=0$.
By \eqref{eq:U}, $f(\overline U)\subset\operatorname{int}I\setminus\overline U$.
Since $f^{-1}(P)=P$ modulo $\nu$, it follows that $f(x)\in O$ for
$\nu$-a.e.\ $x\in\overline U\setminus P$. Hence
\begin{equation}\label{eq:exhaustion}
 S_j\subseteq S_{j+1},\ \bigcup_j S_j=I\setminus P \ \bmod\nu.
\end{equation}
The restriction $\nu|_P$ is invariant, so hypothesis~\textup{(3)} gives
$\nu|_P=\nu(P)\mu$. Since $\overline U\cap K=\varnothing$ by \eqref{eq:U},
we have $\mu(U)=\mu(\overline U)=0$
and hence $\nu(U\cap P)=\nu(P)\mu(U)=0$.

For each $j\geq1$, both $P$ and $S_j$ are invariant modulo $\nu$.
By Lemmas~\ref{lem:positive} and~\ref{lem:additivity},
Proposition~\ref{prop:localgap} and the nonnegativity of entropy,
\[
 \begin{aligned}
 0\leq G(\nu|_{I\setminus P})
 &=G(\nu|_{S_j})+G(\nu|_{I\setminus(P\cup S_j)})\\
 &\leq c_U\Phi\bigl(\nu(U\setminus S_j)\bigr)
 +\log\|Df\|_\infty\,\nu(I\setminus(P\cup S_j)).
 \end{aligned}
\]
By \eqref{eq:exhaustion}, $\nu(U\setminus S_j)\to\nu(U\cap P)=0$
and $\nu(I\setminus(P\cup S_j))\to0$.
Hence $G(\nu|_{I\setminus P})=0$, so Lemma~\ref{lem:positive} gives
$\nu|_{I\setminus P}=0$. Hypothesis~\textup{(3)} now gives $\nu=\mu$,
proving stochastic stability.
\end{proof}

\section{Estimates for the first free return to \texorpdfstring{$U$}{U}}\label{sec:dynamics}

The aim of this section is to establish a transfer operator
estimate for the first free return to a critical neighbourhood $U$
in Proposition~\ref{prop:free-return}.
Starting from $U$, we decompose the random orbit up to the first
free return to $U$ into three pieces, namely one iterate to a
neighbourhood of the critical value $v$, a binding period, and
the first entry into $U$ at or after the end of the binding period.

The following fact is a standard consequence of the non-flatness condition \eqref{eq:nonflat}.

\begin{fact}
There exist constants $C_0\geq1$ and $r_*>0$ such that
the following hold for every $|t|\leq\eps_0$.
For $x\in I$ with $0<d(x,c)\leq r_*$,
\begin{align}
 C_0^{-1}d(x,c)^\ell
 &\leq d(f_t(x),f_t(c))\leq C_0d(x,c)^\ell,\label{eq:nonflat-value}\\
 C_0^{-1}d(x,c)^{\ell-1}
 &\leq |Df_t(x)|\leq C_0d(x,c)^{\ell-1}.\label{eq:nonflat-derivative}
\end{align}
For all $x,y\in I$ with $0<d(x,y)\leq d(x,c)/2$,
\begin{equation}\label{eq:nonflat-distortion}
 \left|\log\frac{|Df_t(y)|}{|Df_t(x)|}\right|
 \leq C_0\frac{d(x,y)}{d(x,c)}.
\end{equation}
\end{fact}

The next proposition gives a random expansion estimate. The following lemma
controls distortion along a random orbit.

\begin{proposition}[{\cite[Proposition~2.7]{Shen2013}}]\label{prop:outside}
For any neighbourhood $B(c,r)$ with $0<r<r_*$, there exist constants
$C_1=C_1(r)>1$ and $\eta=\eta(r)>0$ such that the following hold
for all sufficiently small $\eps>0$.
\begin{enumerate}
\item\label{item:outside-expansion}
For every $\mathbf t\in\Omega_\eps$ and $n\geq1$,
if $x\in I$ satisfies $f_{\mathbf t}^{\,j}(x)\notin B(c,r)$ for all
$0\leq j<n$, then $|Df_{\mathbf t}^{\,n}(x)|\geq C_1^{-1}e^{\eta n}$.
\item\label{item:outside-survivor}
For every $\mathbf t\in\Omega_\eps$ and $n\geq1$,
$\bigl|\{x\in I:f_{\mathbf t}^{\,j}(x)\notin B(c,r)
\text{ for all }0\leq j<n\}\bigr|\leq C_1 e^{-\eta n}$.
\end{enumerate}
\end{proposition}

\begin{lemma}[ {\cite[Lemma~2.3 and (2.10)]{Shen2013}}]\label{lem:distortion}
There exists $0<\theta_*<1/(6e)$ with the following property.
For $x\in I$, $\mathbf t\in\Omega_\eps$ and $n\geq1$ with
$f_{\mathbf t}^{\,j}(x)\ne c$ for $0\leq j<n$, put
\[
 A(x,\mathbf t,n)=\sum_{j=0}^{n-1}
 \frac{|Df_{\mathbf t}^{\,j}(x)|}{d(f_{\mathbf t}^{\,j}(x),c)} \mbox{ and }
 V_x=\left[x-\frac{\theta_*}{A(x,\mathbf t,n)},
           x+\frac{\theta_*}{A(x,\mathbf t,n)}\right]\cap I.
\]
Then $f_{\mathbf t}^{\,n}$ maps $V_x$ diffeomorphically onto its image and
\[
 |f_{\mathbf t}^{\,j}(V_x)|<\frac{1}{3}d(f_{\mathbf t}^{\,j}(x),c)
 \ \text{for }0\leq j<n.
\]
\end{lemma}

Throughout this section and Section~\ref{sec:return}, take $U=B(c,r_0)$ and $Y$
as in \eqref{eq:U} and \eqref{eq:Y}  where $0<r_0<r_*$
will be chosen in Subsection~\ref{sec:fold-dynamics}.

Let $h\in L^1(I)$. For $t\in[-\eps,\eps]$, the transfer operator
$\mathcal L_{f_t}$ is defined by
\[
 \int_A\mathcal L_{f_t}h(y)\,dy=\int_{f_t^{-1}(A)}h(x)\,dx
 \ \text{for every Borel set }A\subset I.
\]
We define the averaged transfer operator $\mathcal L_\eps$ by
\[
 \mathcal L_\eps h(y)
 =\int_{-\eps}^{\eps}\mathcal L_{f_t}h(y)\,d\theta_\eps
 =\int_I h(x)h_\eps(y-f(x))\,dx
\]
for Lebesgue a.e.\ $y\in I$. For $h\geq0$, we have
$T_\eps(h\,dx)=\mathcal L_\eps h(y)\,dy$.

For $\mathbf t=(t_1,t_2,\ldots)\in\Omega_\eps$ and $n\geq1$, write
\[
 \mathcal L_{\mathbf t}^{\,n}
 =\mathcal L_{f_{t_n}}\circ\cdots\circ\mathcal L_{f_{t_1}}
 =\mathcal L_{f_{\mathbf t}^{\,n}}.
\]
By Fubini's theorem,
\[
 \mathcal L_\eps^{\,n}h
 =\int_{[-\eps,\eps]^n}\mathcal L_{\mathbf t}^{\,n}h\,d\theta_\eps^n.
\]
Since $\mathcal L_\eps$ is a contraction on $L^1(I)$, \eqref{eq:noise}
gives, for every $n\geq1$,
\[
 \|\mathcal L_\eps^{\,n}h\|_\infty
 \leq\frac{L_0}{2\eps}\|\mathcal L_\eps^{\,n-1}h\|_1
 \leq\frac{L_0}{2\eps}\|h\|_1.
\]

\subsection{Estimates outside a critical neighbourhood}

Set $K_\eps h=\mathcal L_\eps(\one_{I\setminus U}h)$.
For $n\geq1$, let
$E_n(\mathbf t)=\{x\in I:f_{\mathbf t}^{\,j}(x)\notin U
\text{ for }0\leq j<n\}$.
By the definition of $K_\eps$ and Fubini's theorem, we have
\[
 K_\eps^{\,n}h
 =\int_{[-\eps,\eps]^n}\mathcal L_{\mathbf t}^{\,n}
 \bigl(\one_{E_n(\mathbf t)}h\bigr)\,d\theta_\eps^n.
\]

\begin{lemma}\label{lem:escape}
There exist $C_2\geq1$ and $\gamma>0$, depending only on $U$, such that
for all sufficiently small $\eps>0$ and all integers $n\geq0$,
\begin{equation}\label{eq:escape}
 \|K_\eps^{\,n}\one_I\|_\infty\leq C_2 e^{-\gamma n}.
\end{equation}
\end{lemma}

\begin{proof}
Apply Proposition~\ref{prop:outside} with $r=r_0/2$ and write
$C_1=C_1(r_0/2)$ and $\gamma=\eta(r_0/2)$.
Fix $n\geq1$, $\mathbf t\in\Omega_\eps$ and $x\in E_n(\mathbf t)$.
Since $d(f_{\mathbf t}^{\,j}(x),c)\geq r_0\geq r_0/2$ for $0\leq j<n$, the chain rule and
Proposition~\ref{prop:outside}\ref{item:outside-expansion} give
\[
 \begin{aligned}
 \frac{A(x,\mathbf t,n)}{|Df_{\mathbf t}^{\,n}(x)|}
 &=\sum_{j=0}^{n-1}
 \frac{1}{d(f_{\mathbf t}^{\,j}(x),c)
 |Df_{\sigma^j\mathbf t}^{\,n-j}(f_{\mathbf t}^{\,j}(x))|}\\
 &\leq\frac{C_1}{r_0}\sum_{j=0}^{n-1}e^{-\gamma(n-j)}
 \leq\frac{C_1}{r_0(e^\gamma-1)}.
 \end{aligned}
\]
Let $V_x$ be given by Lemma~\ref{lem:distortion}. For $0\leq j<n$, we have
$\dist(c,f_{\mathbf t}^{\,j}(V_x))\geq\tfrac23 d(f_{\mathbf t}^{\,j}(x),c)
\geq 2r_0/3>r_0/2$.
Since $A(x,\mathbf t,n)\geq1$, we have $|V_x|\geq\theta_*/A(x,\mathbf t,n)$. Thus
\[
 \frac{1}{|Df_{\mathbf t}^{\,n}(x)|}
 \leq\frac{C_1}{r_0(e^\gamma-1)A(x,\mathbf t,n)}
 \leq\frac{C_1}{\theta_* r_0(e^\gamma-1)}|V_x|.
\]

Fix $y\in I$ and consider all $x\in E_n(\mathbf t)$ with $f_{\mathbf t}^{\,n}(x)=y$.
The intervals $V_x$ are pairwise disjoint. Since $f_{\mathbf t}^{\,j}(V_x)\cap B(c,r_0/2)=\varnothing$ for $0\leq j<n$,
Proposition~\ref{prop:outside}\ref{item:outside-survivor} gives
\[
 \sum_{\substack{x\in E_n(\mathbf t)\\f_{\mathbf t}^{\,n}(x)=y}}
 \frac{1}{|Df_{\mathbf t}^{\,n}(x)|}
 \leq\frac{C_1}{\theta_* r_0(e^\gamma-1)}\sum_x|V_x|
 \leq\frac{C_1^2}{\theta_* r_0(e^\gamma-1)}e^{-\gamma n}.
\]
For Lebesgue a.e.\ $y\in I$, iteration of $K_\eps$ and change of variables give
\[
 K_\eps^{\,n}\one_I(y)
 =\int_{[-\eps,\eps]^n}
 \sum_{\substack{x\in E_n(\mathbf t)\\f_{\mathbf t}^{\,n}(x)=y}}
 \frac{1}{|Df_{\mathbf t}^{\,n}(x)|}\,d\theta_\eps^n.
\]
Taking the $L^\infty$-norm in $y$ gives \eqref{eq:escape} for $n\geq1$.
Since $K_\eps^{\,0}\one_I=\one_I$, we may take
\[
 C_2=\max\left\{1,\frac{C_1^2}{\theta_* r_0(e^\gamma-1)}\right\}.\qedhere
\]
\end{proof}

\subsection{One step from the critical neighbourhood}\label{sec:fold-dynamics}

Put $\kappa=1/(8C_0)$. From now on, we fix $r_0$ small enough that
\[
 2C_0r_0^\ell<\min\{\kappa d(v,c),\eps_0\}.
\]
For $0<\eps\leq C_0r_0^\ell$, let $J_\eps\geq0$ be the unique integer such that
\[
 C_0(2^{-J_\eps}r_0)^\ell\leq\eps<C_0(2^{-(J_\eps-1)}r_0)^\ell.
\]
We partition $U$ into
\[
 \begin{aligned}
 A_j&=B(c,2^{-j}r_0)\setminus B(c,2^{-(j+1)}r_0),
 &&0\leq j<J_\eps,\\
 A_{J_\eps}&=B(c,2^{-J_\eps}r_0).
 \end{aligned}
\]
For each $0\leq j\leq J_\eps$, define the \emph{binding scale} associated with $A_j$ by
\[
 \tau_j=
 \begin{cases}
 C_0(2^{-j}r_0)^\ell, & 0\leq j<J_\eps,\\
 \eps, & j=J_\eps,
 \end{cases}
\]
and put $B_j=B(v,2\tau_j)$ for $0\leq j\leq J_\eps$.
For $x\in A_j$ and $|t|\leq\eps$, \eqref{eq:nonflat-value} gives
$|f_t(x)-v|<C_0(2^{-j}r_0)^\ell+\eps\leq2\tau_j$.
Hence $f_t(A_j)\subset B_j$.

\begin{lemma}\label{lem:fold-density}
For $0\leq j\leq J_\eps$ and Lebesgue a.e.\ $y\in I$,
\[
 \mathcal L_\eps\left(\frac{\one_{A_j}}{|A_j|}\right)(y)
 \leq C_3\,\frac{\one_{B_j}(y)}{|B_j|},
\]
where $C_3=\max\{2^{\ell+2}C_0^2,2L_0\}$.
\end{lemma}

\begin{proof}
By \eqref{eq:nonflat-derivative}, for $j<J_\eps$ we have
\[
 \inf_{x\in A_j}|Df(x)|
 \geq C_0^{-1}\inf_{x\in A_j}d(x,c)^{\ell-1}
 =C_0^{-1}(2^{-(j+1)}r_0)^{\ell-1}.
\]
For $|t|\leq\eps$, we have $f_t(A_j)\subset B_j$ and each point
has at most two preimages under $f_t$. Thus for Lebesgue a.e.\ $y\in I$,
\[
 \begin{aligned}
 \mathcal L_{f_t}\left(\frac{\one_{A_j}}{|A_j|}\right)(y)
 &=\frac{1}{|A_j|}
 \sum_{f_t(x)=y}\frac{\one_{A_j}(x)}{|Df_t(x)|}
 =\frac{\one_{B_j}(y)}{|A_j|}
 \sum_{\substack{x\in A_j\\ f_t(x)=y}}\frac{1}{|Df_t(x)|}\\
 &\leq\frac{2\,\one_{B_j}(y)}{(2^{-j}r_0)\inf_{x\in A_j}|Df(x)|}
 \leq \frac{2^\ell C_0\,\one_{B_j}(y)}{(2^{-j}r_0)^\ell}
 =\frac{2^\ell C_0^2}{\tau_j}\one_{B_j}(y).
 \end{aligned}
\]
Integrating with respect to $\theta_\eps$ and using $|B_j|=4\tau_j$ gives
\[
 \mathcal L_\eps\left(\frac{\one_{A_j}}{|A_j|}\right)(y)
 =\int_{-\eps}^{\eps}
 \mathcal L_{f_t}\left(\frac{\one_{A_j}}{|A_j|}\right)(y)\,d\theta_\eps
 \leq\frac{2^\ell C_0^2}{\tau_j}\one_{B_j}(y)
 \leq C_3\,\frac{\one_{B_j}(y)}{|B_j|}.
\]
For $j=J_\eps$, we have $\tau_j=\eps$ and $|B_j|=4\eps$. By \eqref{eq:noise},
\[
 \mathcal L_\eps\left(\frac{\one_{A_j}}{|A_j|}\right)(y)
 =\frac1{|A_j|}\int_{A_j}h_\eps(y-f(x))\,dx
 \leq\frac{L_0}{2\eps}\one_{B_j}(y)
 =2L_0\,\frac{\one_{B_j}(y)}{|B_j|}
 \leq C_3\,\frac{\one_{B_j}(y)}{|B_j|}.\qedhere
\]
\end{proof}

\subsection{Binding periods}

For $j\geq0$, put $v_j=f^j(v)$, $d_j=d(v_j,c)$ and $D_j=|Df^j(v)|$.
All $d_j$ and $D_j$ are positive, since $c$ is nonperiodic, and $D_0=1$.

\begin{definition}
For $j\geq0$, define the \emph{shadow interval} at time $j$ by
\[
 \Delta_j=\left[v_j-\frac{\kappa d_j}{(j+1)^{3/2}},\,
            v_j+\frac{\kappa d_j}{(j+1)^{3/2}}\right].
\]
For $\eps\leq\tau\leq C_0r_0^\ell$, the \emph{binding time} $m=m(\tau,\eps)$
is the minimal $j\geq0$ such that $f_{\mathbf t}^{\,j}(B(v,2\tau))\not\subseteq \Delta_j$
for some $\mathbf t\in\Omega_\eps$.
\end{definition}

Writing
\begin{equation}\label{eq:b}
 b_j=b_j(\tau,\eps)=
 \sup_{\substack{x\in B(v,2\tau)\\ \mathbf t\in\Omega_\eps}}
 d(f_{\mathbf t}^{\,j}(x),v_j),
\end{equation}
we have
\begin{equation}\label{eq:stopbinding}
 m=\min\left\{j\geq0:b_j>\frac{\kappa d_j}{(j+1)^{3/2}}\right\}.
\end{equation}
Since $b_0=2\tau\leq2C_0r_0^\ell\leq\kappa d_0$, we have $m\geq1$.
For $j\geq1$, note that $b_j\geq\eps$.
Thus $m<\infty$ since $\kappa d_j/(j+1)^{3/2}\to0$.
By definition, for every $x\in B(v,2\tau)$, $\mathbf t\in\Omega_\eps$
and $0\leq j<m$, we have
\begin{equation}\label{eq:bindinggeometry}
 \frac{d(f_{\mathbf t}^{\,j}(x),v_j)}{d_j}
 \leq\frac{b_j}{d_j}\leq\frac{\kappa}{(j+1)^{\frac32}}.
\end{equation}

\begin{lemma}[Binding estimates, cf.~{\cite[Lemma~2.5]{Shen2013}}]\label{lem:binding}
Let $\eps\leq\tau\leq C_0r_0^\ell$ and $m=m(\tau,\eps)$.
For every $\mathbf t\in\Omega_\eps$, the map $f_{\mathbf t}^{\,k}$ is strictly
monotone on $B(v,2\tau)$ for $0\leq k\leq m$.
Moreover, for every $x\in B(v,2\tau)$ and $0\leq i<k\leq m$,
\begin{equation}\label{eq:partialderivatives}
 \frac{D_k}{2D_i}
 \leq\left|D(f_{t_k}\circ\cdots\circ f_{t_{i+1}})
          (f_{\mathbf t}^{\,i}(x))\right|
 \leq\frac{2D_k}{D_i}.
\end{equation}
Consequently, for $0\leq j\leq m$,
\begin{equation}\label{eq:binding-width}
 b_j\leq 2D_j\left(2\tau+\eps\sum_{i=1}^jD_i^{-1}\right).
\end{equation}
\end{lemma}

\begin{proof}
For $0\leq j<m$, we have $f_{\mathbf t}^{\,j}(B(v,2\tau))\subseteq \Delta_j$ and $c\notin \Delta_j$.
Thus $f_{\mathbf t}^{\,k}$ is strictly monotone on $B(v,2\tau)$ for $0\leq k\leq m$.
For $0\leq i<k\leq m$, the chain rule, \eqref{eq:nonflat-distortion}
and \eqref{eq:bindinggeometry} give
\[
 \left|\log\prod_{j=i}^{k-1}
 \frac{|Df(f_{\mathbf t}^{\,j}(x))|}{|Df(v_j)|}\right|
 \leq C_0\sum_{j=i}^{k-1}\frac{b_j}{d_j}
 \leq\frac18\sum_{j=i}^{k-1}(j+1)^{-3/2}\leq\frac38<\log 2,
\]
which proves \eqref{eq:partialderivatives}.

For $1\leq j\leq m$, \eqref{eq:partialderivatives} and $f_t=f+t$ give
\[
 |Df_{\mathbf t}^{\,j}(x)|\leq2D_j,\ 
 \left|\frac{\partial}{\partial t_i}f_{\mathbf t}^{\,j}(x)\right|
 =\prod_{k=i}^{j-1}|Df(f_{\mathbf t}^{\,k}(x))|
 \leq\frac{2D_j}{D_i} \ (1\leq i\leq j),
\]
where the product is $1$ for $i=j$.
By the mean value theorem and the above derivative estimates, we obtain
\[
 d(f_{\mathbf t}^{\,j}(x),v_j)
 \leq 2D_j d(x,v)+\sum_{i=1}^j\frac{2D_j}{D_i}|t_i|.
\]
Taking the supremum in \eqref{eq:b} gives \eqref{eq:binding-width}.
For $j=0$ the estimate follows from $b_0=2\tau$.
\end{proof}

By Lemma~\ref{lem:binding}, $f_{\mathbf t}^{\,m}(B(v,2\tau))$ is an open interval.
Hence \eqref{eq:b} gives $d(f_{\mathbf t}^{\,m}(x),v_m)<b_m$ for every
$x\in B(v,2\tau)$ and $\mathbf t\in\Omega_\eps$.
Since $b_m\leq\|Df\|_\infty b_{m-1}+\eps$ and $b_{m-1}\geq\eps$,
\eqref{eq:bindinggeometry} with $j=m-1$ gives
\[
 b_m\leq(1+\|Df\|_\infty)b_{m-1}
 \leq\frac{\kappa(1+\|Df\|_\infty)}{m^{3/2}}.
\]
Using $m+1\leq 2m$, we obtain
\begin{equation}\label{eq:bindingendpoint}
 d(f_{\mathbf t}^{\,m}(x),v_m)
 <b_m\leq\frac{2^{\frac32}\kappa(1+\|Df\|_\infty)}{(m+1)^{\frac32}}.
\end{equation}

Put $N=m+1$ and $\delta_m=\delta_m(\tau,\eps)=d_m+b_m(\tau,\eps)$.
For every $x\in B(v,2\tau)$ and $\mathbf t\in\Omega_\eps$, we have
\[
 d(f_{\mathbf t}^{\,m}(x),c)
 \leq d(f_{\mathbf t}^{\,m}(x),v_m)+d(v_m,c)
 <b_m+d_m=\delta_m.
\]
Hence $f_{\mathbf t}^{\,m}(B(v,2\tau))\subset B(v_m,b_m)\subset B(c,\delta_m)$.

\needspace{6\baselineskip}
\begin{corollary}\label{cor:binding-radius}
For $\eps\leq\tau\leq C_0r_0^\ell$, we have $\delta_m>(\tau/C_0)^{1/\ell}$.
\end{corollary}

\begin{proof}
Since $K\subset\omega(c)$, choose $n_k\to\infty$ with $f^{n_k}(c)\to z\in K$.
By continuity and $f(K)=K$, we have $f^{n_k+i}(c)\to f^i(z)\in K$ for $1\leq i\leq m+1$.
Hence by \eqref{eq:U}, for all sufficiently large $k$,
$d(f^{n_k+i}(c),c)>r_0\geq(\tau/C_0)^{1/\ell}$ for all such $i$.
Let $n\geq0$ be minimal such that
\[
 d(f^{n+i}(c),c)\geq(\tau/C_0)^{1/\ell} \ \text{for }1\leq i\leq m+1.
\]
Clearly, $f^{n+1}(c)\in B(v,2\tau)$ if $n=0$.
If $n\geq1$, minimality gives
$d(f^n(c),c)<(\tau/C_0)^{1/\ell}$, so \eqref{eq:nonflat-value} gives
$d(f^{n+1}(c),v)\leq C_0d(f^n(c),c)^\ell<\tau$.
Applying \eqref{eq:bindingendpoint} with $x=f^{n+1}(c)$ and $\mathbf t=\mathbf 0$, we obtain
\[
 (\tau/C_0)^{1/\ell}\leq d(f^{n+m+1}(c),c)<d_m+b_m=\delta_m.\qedhere
\]
\end{proof}

\begin{proposition}\label{prop:binding-density}
Let $C_4=8L_0(1+\kappa^{-1})$.
For $\eps\leq\tau\leq C_0r_0^\ell$ and Lebesgue a.e.\ $y\in I$,
\begin{equation}\label{eq:bindingdensity}
 \mathcal L_\eps^{\,m}\left(\frac{\one_{B(v,2\tau)}}{4\tau}\right)(y)
 \leq C_4 N^{\frac52}\frac{\one_{B(c,\delta_m)}(y)}{|B(c,\delta_m)|}.
\end{equation}
\end{proposition}

\begin{proof}
Put $W_m=\max\{\tau D_m,\max_{1\leq i\leq m}\eps D_m/D_i\}$.
By \eqref{eq:binding-width} with $j=m$,
\[
 b_m\leq4\tau D_m+2\eps\sum_{i=1}^m\frac{D_m}{D_i}
 \leq2(m+2)W_m\leq4NW_m.
\]
By \eqref{eq:stopbinding}, $d_m<N^{3/2}b_m/\kappa$, so
\begin{equation}\label{eq:RW}
 \frac{\delta_m}{W_m}
 <\left(1+\frac{N^{\frac32}}\kappa\right)\frac{b_m}{W_m}
 \leq4(1+\kappa^{-1})N^{\frac52}.
\end{equation}

Let $A\subset I$ be Borel. By Lemma~\ref{lem:binding} and \eqref{eq:bindingendpoint},
for every $\mathbf t\in\Omega_\eps$, $f_{\mathbf t}^{\,m}$ maps $B(v,2\tau)$
monotonically into $B(c,\delta_m)$.

If $W_m=\tau D_m$, \eqref{eq:partialderivatives} with $i=0$ and $k=m$
gives $|Df_{\mathbf t}^{\,m}(x)|\geq D_m/2$ for all $x\in B(v,2\tau)$.
By Fubini's theorem and the change of variables from $x$ to
$y=f_{\mathbf t}^{\,m}(x)$ for fixed $\mathbf t$, we obtain
\[
 \begin{aligned}
 \int_A\mathcal L_\eps^{\,m}
 \left(\frac{\one_{B(v,2\tau)}}{4\tau}\right)(y)\,dy
 &=\int_{[-\eps,\eps]^m}
 \left(\frac1{4\tau}\int_{B(v,2\tau)}
 \one_A(f_{\mathbf t}^{\,m}(x))\,dx\right)d\theta_\eps^m\\
 &\leq\frac1{4\tau}\cdot\frac{2}{D_m}|A\cap B(c,\delta_m)|
 =\frac1{2W_m}|A\cap B(c,\delta_m)|.
 \end{aligned}
\]

If $W_m=\eps D_m/D_i$ for some $1\leq i\leq m$, fix $x\in B(v,2\tau)$
and $t_j\in[-\eps,\eps]$ for $1\leq j\leq m$, $j\ne i$.
For $t_i\in[-\eps,\eps]$, the derivative formula in the proof of
Lemma~\ref{lem:binding} and \eqref{eq:partialderivatives} give
\[
 \left|\frac{\partial}{\partial t_i}f_{\mathbf t}^{\,m}(x)\right|
 \geq\frac{D_m}{2D_i}=\frac{W_m}{2\eps},
\]
where the derivative equals $1$ if $i=m$.
By Fubini's theorem, \eqref{eq:noise} and the change of variables from $t_i$
to $y=f_{\mathbf t}^{\,m}(x)$, we obtain
\[
 \begin{aligned}
 \int_A\mathcal L_\eps^{\,m}
 \left(\frac{\one_{B(v,2\tau)}}{4\tau}\right)(y)\,dy
 &=\frac1{4\tau}\int_{B(v,2\tau)}
 \int_{[-\eps,\eps]^{m-1}}
 \left(\int_{-\eps}^{\eps}
 \one_A(f_{\mathbf t}^{\,m}(x))h_\eps(t_i)\,dt_i\right)d\theta_\eps^{m-1}\,dx\\
 &\leq\frac{L_0}{2\eps}\cdot\frac{2D_i}{D_m}|A\cap B(c,\delta_m)|
 =\frac{L_0}{W_m}|A\cap B(c,\delta_m)|.
 \end{aligned}
\]
Since $A$ is arbitrary, \eqref{eq:RW} and the choice of $C_4$ give, for Lebesgue a.e.\ $y\in I$,
\[
 \mathcal L_\eps^{\,m}\left(\frac{\one_{B(v,2\tau)}}{4\tau}\right)(y)
 \leq\frac{L_0}{W_m}\one_{B(c,\delta_m)}(y)
 \leq C_4 N^{\frac52}\frac{\one_{B(c,\delta_m)}(y)}{|B(c,\delta_m)|}.\qedhere
\]
\end{proof}

\begin{corollary}\label{cor:binding-hit}
For each $Y$ satisfying \eqref{eq:Y}, there exist $J_Y\in\mathbb N$ and
$\tau_Y>0$ depending only on $f$ and $Y$ such that the following hold for every
$\eps\leq\tau\leq C_0r_0^\ell$ and $\mathbf t\in\Omega_\eps$.
\begin{enumerate}
\item $f_{\mathbf t}^{\,j}(B(v,2\tau))\cap Y=\varnothing$ for all $\min\{m,J_Y\}<j\leq m$.
\item If $\tau<\tau_Y$, then $f_{\mathbf t}^{\,j}(B(v,2\tau))\cap Y=\varnothing$
for all $0\leq j\leq m$.
\end{enumerate}
Moreover, there exists $C_{U,Y}>0$ such that for $\eps\leq\tau\leq C_0r_0^\ell$
with $\tau\geq\tau_Y$, $0\leq j\leq\min\{m,J_Y\}$ and Lebesgue a.e.\ $y\in I$,
\[
 \mathcal L_\eps^{\,j}\left(\frac{\one_{B(v,2\tau)}}{4\tau}\right)(y)
 \leq C_{U,Y}.
\]
\end{corollary}

\begin{proof}
Put $\delta=\dist(Y,P)>0$ and choose $J_Y\in\mathbb N$ so that
$2^{3/2}\kappa(1+\|Df\|_\infty)/(J_Y+1)^{3/2}<\delta$.
To prove \textup{(1)}, we may assume $J_Y<m$, since otherwise there is no $j$ to choose.
Fix an integer $j$ with $J_Y<j\leq m$.
By \eqref{eq:bindinggeometry} for $j<m$ and \eqref{eq:bindingendpoint} for $j=m$,
we have for every $x\in B(v,2\tau)$
\[
 d(f_{\mathbf t}^{\,j}(x),v_j)\leq b_j
 \leq\frac{2^{\frac32}\kappa(1+\|Df\|_\infty)}{(j+1)^{\frac32}}
 <\delta.
\]
Since $v_j\in P$ and $\delta=\dist(Y,P)$, this proves \textup{(1)}.

By \textup{(1)}, it remains to prove \textup{(2)} for $0\leq j\leq\min\{m,J_Y\}$.
Since $v_0,\ldots,v_{J_Y}\in P$, continuity of the first $J_Y$ iterates in the
initial point and the noise parameters gives $\tau_Y>0$ such that, whenever
$\eps\leq\tau<\tau_Y$ and $\mathbf t\in\Omega_\eps$,
$f_{\mathbf t}^{\,j}(B(v,2\tau))\cap Y=\varnothing$ for all $0\leq j\leq J_Y$.

Finally, suppose that $\tau\geq\tau_Y$.
By Lemma~\ref{lem:binding}, $f_{\mathbf t}^{\,j}$ is strictly monotone on
$B(v,2\tau)$ and satisfies
\[
 |Df_{\mathbf t}^{\,j}(x)|\geq\frac{D_j}{2},\ x\in B(v,2\tau),\ 0\leq j\leq\min\{m,J_Y\}.
\]
For every Borel set $A\subset I$, Fubini's theorem and the change of
variables $y=f_{\mathbf t}^{\,j}(x)$ on $B(v,2\tau)$ give
\[
 \begin{aligned}
 \int_A\mathcal L_\eps^{\,j}\left(\frac{\one_{B(v,2\tau)}}{4\tau}\right)(y)\,dy
 &=\frac1{4\tau}\int_{\Omega_\eps}
 \int_{A\cap f_{\mathbf t}^{\,j}(B(v,2\tau))}
 \frac{dy}{|Df_{\mathbf t}^{\,j}((f_{\mathbf t}^{\,j})^{-1}(y))|}\,
 d\theta_\eps^{\mathbb N}\\
 &\leq\frac{|A|}{2\tau D_j}
 \leq\frac{|A|}{2\tau_Y\min_{0\leq k\leq J_Y}D_k}
 =C_{U,Y}|A|.
 \end{aligned}
\]
Since $A$ is arbitrary, the operator estimate holds for Lebesgue a.e.\ $y\in I$.
\end{proof}

\subsection{First free return}

Take $C_2$, $\gamma$ and $\eps>0$ as in Lemma~\ref{lem:escape}, fix $\eps\leq\tau\leq C_0r_0^\ell$
and put $m=m(\tau,\eps)$.
For $x\in B(v,2\tau)$ and
$\mathbf t\in\Omega_\eps$, define
\begin{equation}\label{eq:free-return-time}
 n_{\tau,\eps}(x,\mathbf t)=\inf\{k\geq m:f_{\mathbf t}^{\,k}(x)\in U\},
 \ \inf\varnothing=\infty.
\end{equation}
In the language of \cite{BC1985}, $n_{\tau,\eps}$ is the \emph{first free return} time into $U$.
For $k\geq0$, the left-hand side of \eqref{eq:free-return-density} gives
the density of the first free return to $U$ at time $m+k$.

\begin{proposition}[First free return]\label{prop:free-return}
For every integer $k\geq0$ and Lebesgue a.e.\ $y\in I$,
\begin{equation}\label{eq:free-return-density}
 \one_U(y)K_\eps^{\,k}\mathcal L_\eps^{\,m}
 \left(\frac{\one_{B(v,2\tau)}}{4\tau}\right)(y)
 \leq C_4 C_2 N^{\frac52}e^{-\gamma k}\frac{\one_{B(c,\delta_m)}(y)}{2\delta_m}.
\end{equation}
\end{proposition}

\begin{proof}
By \eqref{eq:bindingdensity} and the positivity of $K_\eps$, for Lebesgue a.e.\ $y\in I$,
\[
 \one_U(y)K_\eps^{\,k}\mathcal L_\eps^{\,m}
 \left(\frac{\one_{B(v,2\tau)}}{4\tau}\right)(y)
 \leq\frac{C_4N^{\frac52}}{2\delta_m}
 \one_U(y)K_\eps^{\,k}\one_{B(c,\delta_m)}(y).
\]
For $k=0$, \eqref{eq:free-return-density} follows since $C_2\geq1$.

For $k\geq1$, we may assume $\delta_m>r_0$, since otherwise
$K_\eps\one_{B(c,\delta_m)}=0$.
Since $U\subset B(c,\delta_m)$, \eqref{eq:escape} gives
\[
 \one_U(y)K_\eps^{\,k}\one_{B(c,\delta_m)}(y)
 \leq\one_U(y)K_\eps^{\,k}\one_I(y)
 \leq C_2e^{-\gamma k}\one_{B(c,\delta_m)}(y).\qedhere
\]
\end{proof}

\section{A weighted estimate for the first return to \texorpdfstring{$Y$}{Y}}\label{sec:return}

Before return to $Y$, a random orbit starting in $Y$ may make several
free returns to $U$. We use the estimates of Section~\ref{sec:dynamics} to
establish a weighted estimate for the first return to $Y$ (Proposition~\ref{prop:long}).

Recall the partition $(A_j)_{j=0}^{J_\eps}$ of $U$ and the definitions
of $\tau_j$ and $B_j$ from Subsection~\ref{sec:fold-dynamics}.
For each depth $0\leq j\leq J_\eps$, let $m_j=m(\tau_j,\eps)$ be the
corresponding \emph{binding time} and put $N_j=m_j+1$.

Write $\Pp_{\eps,m_Y}=m_Y\times\theta_\eps^{\mathbb N}$.
For $x\in Y$ and $\mathbf t\in\Omega_\eps$, define the \emph{first return time} to $Y$ by
\begin{equation}\label{eq:return}
 R_\eps(x,\mathbf t)=\inf\{n\geq1:f_{\mathbf t}^{\,n}(x)\in Y\},\ \ \inf\varnothing=\infty.
\end{equation}

Fix $x\in Y$ and $\mathbf t\in\Omega_\eps$ with $R_\eps=R_\eps(x,\mathbf t)<\infty$.
If $f_{\mathbf t}^{\,j}(x)\notin U$ for $0\leq j<R_\eps$, put $k=0$.
Otherwise, define the \emph{free return times} $1\leq s_1<\cdots<s_k<R_\eps$
recursively as follows:
\begin{enumerate}
\item
$s_1=\min\{1\leq j<R_\eps:f_{\mathbf t}^{\,j}(x)\in U\}$.
\item
Let $j_i\in\{0,\ldots,J_\eps\}$ be the depth of the $i$th free return,
determined by $f_{\mathbf t}^{\,s_i}(x)\in A_{j_i}$.
The associated binding period starts at time $s_i+1$ and has length $m_{j_i}$.
\item
$s_{i+1}=\inf\{j\geq s_i+N_{j_i}:f_{\mathbf t}^{\,j}(x)\in U\}$.
Equivalently, by \eqref{eq:free-return-time},
$s_{i+1}=s_i+1+n_{\tau_{j_i},\eps}(f_{\mathbf t}^{\,s_i+1}(x),\sigma^{s_i+1}\mathbf t)$.
\item
If $s_{i+1}<R_\eps$, continue with \textup{(2)}; otherwise put $k=i$.
\end{enumerate}

Let $\mathcal B_{R_\eps}(x,\mathbf t)=k$ denote the number of free returns to $U$ before time $R_\eps$.
The binding periods that end at or before time $R_\eps$ are indexed by
\[
 \mathcal J_{R_\eps}(x,\mathbf t)
 =\{1\leq i\leq k:s_i+N_{j_i}\leq R_\eps\}.
\]
The intervals $[s_i,s_i+N_{j_i}]$, $i\in\mathcal J_{R_\eps}$, lie in $[0,R_\eps]$
and have disjoint interiors.
Hence
\begin{equation}\label{eq:counts}
 \mathcal B_{R_\eps}\leq\sum_{j=0}^{R_\eps-1}\one_U(f_{\mathbf t}^{\,j}(x)), \
 \#\mathcal J_{R_\eps}\leq \mathcal B_{R_\eps}, \
 \sum_{i\in\mathcal J_{R_\eps}}N_{j_i}\leq R_\eps.
\end{equation}

For a constant $c_U>0$ to be chosen later, define
\begin{equation}\label{eq:cost}
 \mathcal C_{R_\eps}=\mathcal C_{R_\eps}(x,\mathbf t)
 =c_U\Bigl(\mathcal B_{R_\eps}+\sum_{i\in\mathcal J_{R_\eps}}\log(N_{j_i}+1)\Bigr).
\end{equation}

\begin{proposition}\label{prop:long}
For fixed $f$ and $L_0$, there exist $c_U>0$ depending only on $U$ and
$D_{U,Y}\geq1$ depending only on $U$ and $Y$ such that, for all sufficiently small
$\eps>0$ and every Borel set $D\subset Y$,
\begin{equation}\label{eq:long}
 \int_{\{R_\eps<\infty\}}e^{-\mathcal C_{R_\eps}}
 \one_D(f_{\mathbf t}^{\,R_\eps}(x))\,d\Pp_{\eps,m_Y}
 \leq D_{U,Y}m_Y(D).
\end{equation}
\end{proposition}

The logarithmic terms in \eqref{eq:cost} arise from the polynomial loss
$N_{j_i}^{5/2}$ in the density estimate \eqref{eq:bindingdensity}.
For each $i\in\mathcal J_{R_\eps}$, this loss is absorbed by the factor
$(N_{j_i}+1)^{-c_U}$ in $e^{-\mathcal C_{R_\eps}}$.
The factor $e^{-c_U\mathcal B_{R_\eps}}$ ensures that the integral in
\eqref{eq:long} over $\{\mathcal B_{R_\eps}=k\}$ decays exponentially in $k$.

Recall $C_2$ and $\gamma$ from \eqref{eq:escape}, $C_3$ from
Lemma~\ref{lem:fold-density}, and $C_4$ from Proposition~\ref{prop:binding-density}.
Set $C=C_2C_3C_4$.
For fixed $f$, $L_0$ and $U$, $C$ is independent of $\eps$ and $Y$.

For orbits starting in $Y$, the following corollary estimates the first entry
into $U\cup Y$ at positive time.

\begin{corollary}
For all sufficiently small $\eps>0$, every integer $n\geq1$ and
Lebesgue a.e.\ $y\in I$,
\begin{subequations}
\begin{gather}
 K_\eps^{\,n}\left(\frac{\one_Y}{|Y|}\right)(y)
 \leq\frac{C_2}{|Y|}e^{-\gamma n},\label{eq:y-entry-operator}\\
 \one_{U\cup Y}(y)\mathcal L_\eps\left(
 (\one_{I\setminus(U\cup Y)}\mathcal L_\eps)^{n-1}
 \left(\frac{\one_Y}{|Y|}\right)\right)(y)
 \leq\frac{C_2}{|Y|}e^{-\gamma n}\one_{U\cup Y}(y).\label{eq:y-first-entry}
\end{gather}
\end{subequations}
\end{corollary}

\begin{proof}
By positivity, \eqref{eq:y-entry-operator} follows from \eqref{eq:escape},
and \eqref{eq:y-first-entry} follows from \eqref{eq:y-entry-operator}
since $Y\cap U=\varnothing$ and $I\setminus(U\cup Y)\subset I\setminus U$.
\end{proof}

For $r\geq2^{-J_\eps}r_0$ and $0\leq j\leq J_\eps$, put
\[
 q_j(r)=\frac{|A_j|}{2r}\one_{\{A_j\cap B(c,r)\ne\varnothing\}}.
\]
If $j<J_\eps$ and $A_j\cap B(c,r)\ne\varnothing$, then $2^{-(j+1)}r_0<r$,
so $A_j\subset B(c,2r)$. Also $A_{J_\eps}\subseteq B(c,r)$.
By disjointness,
\[
 \sum_{j=0}^{J_\eps}q_j(r)
 =\frac{1}{2r}\sum_{A_j\cap B(c,r)\ne\varnothing}|A_j|
 \leq\frac{|B(c,2r)|}{2r}=2.
\]

For $0\leq j\leq J_\eps$, write
$\delta_{m_j}=\delta_{m_j}(\tau_j,\eps)=d_{m_j}+b_{m_j}(\tau_j,\eps)$.

\begin{lemma}
For $\eps>0$ small, $r\geq2^{-J_\eps}r_0$, $0\leq j\leq J_\eps$
and $a\in\mathbb N_0$, the following estimates hold for Lebesgue a.e.\ $y\in I$.
\begin{subequations}
\begin{align}
 \one_U(y)K_\eps^{\,a}\mathcal L_\eps^{\,N_j}
 \left(\frac{\one_{B(c,r)\cap A_j}}{2r}\right)(y)
 &\leq C q_j(r)N_j^{\frac52}e^{-\gamma a}
 \frac{\one_{B(c,\delta_{m_j})}(y)}{2\delta_{m_j}},\label{eq:binding-continue}\\*
 \one_Y(y)K_\eps^{\,a}\mathcal L_\eps^{\,N_j}
 \left(\frac{\one_{B(c,r)\cap A_j}}{2r}\right)(y)
 &\leq\frac{C q_j(r)N_j^{\frac52}}{2r_0}e^{-\gamma a}\one_Y(y).\label{eq:y-entry-free}
\end{align}
\end{subequations}
\end{lemma}

\begin{proof}
Since $\one_{B(c,r)\cap A_j}/(2r)\leq q_j(r)\one_{A_j}/|A_j|$,
Lemma~\ref{lem:fold-density} gives, for Lebesgue a.e.\ $y\in I$,
\begin{equation}\label{eq:fold-from-ball}
 \mathcal L_\eps\left(\frac{\one_{B(c,r)\cap A_j}}{2r}\right)(y)
 \leq q_j(r)\mathcal L_\eps\left(\frac{\one_{A_j}}{|A_j|}\right)(y)
 \leq C_3q_j(r)\frac{\one_{B_j}(y)}{|B_j|}.
\end{equation}
Since $N_j=1+m_j$, applying $\one_U K_\eps^{\,a}\mathcal L_\eps^{\,m_j}$
to \eqref{eq:fold-from-ball} and then using \eqref{eq:free-return-density} gives
\[
 \begin{aligned}
 \one_U K_\eps^{\,a}\mathcal L_\eps^{\,N_j}
 \left(\frac{\one_{B(c,r)\cap A_j}}{2r}\right)
 &\leq C_3q_j(r)\one_U K_\eps^{\,a}\mathcal L_\eps^{\,m_j}
 \left(\frac{\one_{B_j}}{|B_j|}\right)\\
 &\leq Cq_j(r)N_j^{\frac52}e^{-\gamma a}
 \frac{\one_{B(c,\delta_{m_j})}}{2\delta_{m_j}}.
 \end{aligned}
\]

By \eqref{eq:bindingdensity} and \eqref{eq:fold-from-ball}, we have
\[
 \one_{I\setminus U}\mathcal L_\eps^{\,N_j}
 \left(\frac{\one_{B(c,r)\cap A_j}}{2r}\right)
 \leq C_3 q_j(r) C_4 N_j^{\frac52}
      \frac{\one_{B(c,\delta_{m_j})\setminus U}}{|B(c,\delta_{m_j})|}
 \leq \frac{C_3 q_j(r) C_4 N_j^{\frac52}}{2r_0}\one_I.
\]
If $\delta_{m_j}\leq r_0$, then $B(c,\delta_{m_j})\subseteq U$ and the middle term vanishes.
Otherwise, $|B(c,\delta_{m_j})|=2\delta_{m_j}>2r_0$.
Since $Y\cap U=\varnothing$ and $K_\eps h=\mathcal L_\eps(\one_{I\setminus U}h)$,
we have $\one_Y K_\eps^{\,a}(\one_{I\setminus U}h)=\one_Y K_\eps^{\,a}h$
for all $a\in\mathbb N_0$. Applying $\one_Y K_\eps^{\,a}$ to the above
inequality and using \eqref{eq:escape} gives \eqref{eq:y-entry-free}.
\end{proof}

\begin{corollary}
For $0<\eps\leq C_0r_0^\ell$, $r\geq2^{-J_\eps}r_0$
and all integers $0\leq j\leq J_\eps$ and $1\leq s\leq N_j$,
the following estimate holds for Lebesgue a.e.\ $y\in I$.
\begin{equation}\label{eq:y-entry-binding}
 \one_Y(y)\mathcal L_\eps^{\,s}
 \left(\frac{\one_{B(c,r)\cap A_j}}{2r}\right)(y)
 \leq C C_{U,Y}q_j(r)\one_{\{s\leq J_Y+1\}}\one_Y(y).
\end{equation}
Here $C_{U,Y}$ is the constant in Corollary~\ref{cor:binding-hit}.
\end{corollary}

\begin{proof}
Since $1\leq s\leq N_j=m_j+1$, we have $0\leq s-1\leq m_j$.
We apply Corollary~\ref{cor:binding-hit} with $\tau=\tau_j$ to $B_j=B(v,2\tau_j)$.
If $s-1>J_Y$ or $\tau_j<\tau_Y$, then
$f_{\mathbf t}^{\,s-1}(B_j)\cap Y=\varnothing$ for every $\mathbf t\in\Omega_\eps$,
so $\mathcal L_\eps^{\,s-1}(\one_{B_j}/|B_j|)$ vanishes a.e.\ on $Y$.
If $s-1\leq J_Y$ and $\tau_j\geq\tau_Y$, the same corollary bounds this density by $C_{U,Y}$.
Thus, for Lebesgue a.e.\ $y\in I$,
\[
 \one_Y(y)\mathcal L_\eps^{\,s-1}
 \left(\frac{\one_{B_j}}{|B_j|}\right)(y)
 \leq C_{U,Y}\one_{\{s\leq J_Y+1\}}\one_Y(y).
\]
Applying $\one_Y\mathcal L_\eps^{\,s-1}$ to \eqref{eq:fold-from-ball} and using
this estimate and $C_3\leq C$ gives \eqref{eq:y-entry-binding}.
\end{proof}

\begin{proof}[Proof of Proposition~\ref{prop:long}]
Set
\[
 \begin{gathered}
 T=2C\left[(J_Y+1)C_{U,Y}
                  +\frac1{2r_0(1-e^{-\gamma})}\right],\\
 c_U=\log\left(\frac{4C}{1-e^{-\gamma}}\right),\ 
 D_{U,Y}=\frac{C}{1-e^{-\gamma}}+r_0 T.
 \end{gathered}
\]
Since $C\geq C_3>8$, we have $c_U>\log 32>\frac52$.

Fix a Borel set $D\subset Y$. On $\{R_\eps<\infty,\,\mathcal B_{R_\eps}=0\}$, we have
$e^{-\mathcal C_{R_\eps}}=1$ and $f_{\mathbf t}^{\,j}(x)\notin U\cup Y$
for $1\leq j<R_\eps$. Integrating \eqref{eq:y-first-entry} over $D$ and using
Fubini's theorem and $C_2\leq C$, we obtain
\[
 \begin{gathered}
 \int_{\{R_\eps<\infty,\,\mathcal B_{R_\eps}=0\}}
 e^{-\mathcal C_{R_\eps}}\one_D(f_{\mathbf t}^{\,R_\eps}(x))\,d\Pp_{\eps,m_Y}
 =\sum_{n=1}^\infty
 \int_{\{R_\eps=n,\,\mathcal B_{R_\eps}=0\}}
 \one_D(f_{\mathbf t}^{\,n}(x))\,d\Pp_{\eps,m_Y}\\
 \leq C_2m_Y(D)\sum_{n=1}^\infty e^{-\gamma n}
 \leq\frac{C}{1-e^{-\gamma}}m_Y(D).
 \end{gathered}
\]

We now consider $\{R_\eps<\infty,\,\mathcal B_{R_\eps}\geq1\}$. Recall that $s_1$ is the first entry time into $U$.
Summing \eqref{eq:y-entry-operator} over $s_1\geq1$ and using $C_2\leq C$ gives
\begin{equation}\label{eq:first-U-sum}
 \one_U\sum_{s_1=1}^\infty K_\eps^{\,s_1}\left(\frac{\one_Y}{|Y|}\right)
 \leq\frac{C}{|Y|(1-e^{-\gamma})}\one_U
 =\frac{2r_0 C}{|Y|(1-e^{-\gamma})}\frac{\one_U}{2r_0}.
\end{equation}

Fix $k\geq1$. On $\{R_\eps<\infty,\,\mathcal B_{R_\eps}=k\}$, put
\[
 a_i=s_{i+1}-s_i-N_{j_i}\ (1\leq i<k),\ 
 s=R_\eps-s_k.
\]
Thus $a_i$ is the waiting time from the end of the $i$th binding period
to the next entry into $U$, and $s$ is the time from the last free return
to $U$ until the return to $Y$.
The first entry time $s_1$, the depths $\mathbf j=(j_1,\ldots,j_k)$,
the waiting times $\mathbf a=(a_1,\ldots,a_{k-1})$ and $s$ determine
\[
 s_{i+1}=s_i+N_{j_i}+a_i\ (1\leq i<k),\ 
 n=R_\eps=s_1+\sum_{i=1}^{k-1}(N_{j_i}+a_i)+s.
\]
For $s_1,s\in\mathbb N$, $\mathbf j\in\{0,\ldots,J_\eps\}^k$ and
$\mathbf a\in\mathbb N_0^{k-1}$, let $H=H(s_1,\mathbf j,\mathbf a,s)$ be the set
of all $(x,\mathbf t)\in Y\times\Omega_\eps$ with this record.
For $k=1$, $\mathbf a$ is the empty tuple. Put
\[
 \mathcal I_H(D)=\int_H e^{-\mathcal C_{R_\eps}}
 \one_D(f_{\mathbf t}^{\,n}(x))\,d\Pp_{\eps,m_Y}.
\]
Since the nonempty sets $H$ partition $\{R_\eps<\infty,\,\mathcal B_{R_\eps}=k\}$,
Tonelli's theorem gives
\begin{equation}\label{eq:return-sum-order}
 \int_{\{R_\eps<\infty,\,\mathcal B_{R_\eps}=k\}}
 e^{-\mathcal C_{R_\eps}}\one_D(f_{\mathbf t}^{\,R_\eps}(x))\,d\Pp_{\eps,m_Y}
 =\sum_{s_1\geq1}\sum_{\mathbf j}\sum_{\mathbf a}\sum_{s\geq1}\mathcal I_H(D).
\end{equation}

Fix $H=H(s_1,\mathbf j,\mathbf a,s)$. By \eqref{eq:cost},
\[
 \mathcal I_H(D)
 =e^{-c_U k}\Bigl(\prod_{\substack{1\leq i\leq k\\s_i+N_{j_i}\leq n}}
 (N_{j_i}+1)^{-c_U}\Bigr)
 \int_H\one_D(f_{\mathbf t}^{\,n}(x))\,d\Pp_{\eps,m_Y}.
\]
For the first entry into $U$ at time $s_1$, put
$\mathcal V_{Y\to U}^{(s_1)}h=\one_U K_\eps^{\,s_1}(\one_Y h)$.
For $0\leq j\leq J_\eps$, $a\in\mathbb N_0$ and $s\in\mathbb N$, put
\[
 \begin{aligned}
 \mathcal V_{U\to U}^{(j,a)}h
 &=\frac{e^{-c_U}}{(N_j+1)^{c_U}}\one_U
 K_\eps^{\,a}\mathcal L_\eps^{\,N_j}(\one_{A_j}h),\\
 \mathcal V_{U\to Y}^{(j,s)}h
 &=e^{-c_U}\one_Y
 \begin{cases}
 \mathcal L_\eps^{\,s}(\one_{A_j}h), & 1\leq s<N_j,\\
 (N_j+1)^{-c_U}K_\eps^{\,s-N_j}\mathcal L_\eps^{\,N_j}(\one_{A_j}h),
 & s\geq N_j.
 \end{cases}
 \end{aligned}
\]

For nonnegative $h\in L^1(I)$, we use
$\mathcal L_\eps(\one_{I\setminus Y}h)\leq\mathcal L_\eps h$
during binding and
$\mathcal L_\eps(\one_{I\setminus(U\cup Y)}h)\leq\mathcal L_\eps(\one_{I\setminus U}h)=K_\eps h$
whenever the orbit is required to avoid both $U$ and $Y$.
At each free return time $s_i$, $\one_{A_{j_i}}\one_U=\one_{A_{j_i}}$
since $A_{j_i}\subset U$.
Hence, by Fubini's theorem, we obtain
\[
 \mathcal I_H(D)\leq
 \int_D \mathcal V_{U\to Y}^{(j_k,s)}
 \mathcal V_{U\to U}^{(j_{k-1},a_{k-1})}\cdots
 \mathcal V_{U\to U}^{(j_1,a_1)}
 \mathcal V_{Y\to U}^{(s_1)}\left(\frac{\one_Y}{|Y|}\right)(y)\,dy.
\]
For $k=1$, only the first and last operators occur.

Denote by $\mathcal V_{Y\to U}$, $\mathcal V_{U\to U}$ and $\mathcal V_{U\to Y}$
the sums of the above operators over $s_1$, $(j,a)$ and $(j,s)$, respectively.
By Tonelli's theorem, we obtain
\[
 \begin{aligned}
 &\sum_{s_1\geq1}\sum_{\mathbf j}\sum_{\mathbf a}\sum_{s\geq1}
 \mathcal V_{U\to Y}^{(j_k,s)}
 \mathcal V_{U\to U}^{(j_{k-1},a_{k-1})}\cdots
 \mathcal V_{U\to U}^{(j_1,a_1)}\mathcal V_{Y\to U}^{(s_1)}
 \left(\frac{\one_Y}{|Y|}\right)\\
 &=\sum_{j_k=0}^{J_\eps}\sum_{s\geq1}\mathcal V_{U\to Y}^{(j_k,s)}
 \sum_{j_{k-1}=0}^{J_\eps}\sum_{a_{k-1}\geq0}\mathcal V_{U\to U}^{(j_{k-1},a_{k-1})}
 \cdots
 \sum_{j_1=0}^{J_\eps}\sum_{a_1\geq0}\mathcal V_{U\to U}^{(j_1,a_1)}
 \sum_{s_1\geq1}\mathcal V_{Y\to U}^{(s_1)}
 \left(\frac{\one_Y}{|Y|}\right)\\
 &=\mathcal V_{U\to Y}\mathcal V_{U\to U}^{\,k-1}\mathcal V_{Y\to U}
 \left(\frac{\one_Y}{|Y|}\right).
 \end{aligned}
\]
The bound for $\mathcal I_H(D)$, \eqref{eq:first-U-sum} and positivity now give
\begin{equation}\label{eq:record-composition}
 \begin{aligned}
 \sum_{s_1\geq1}\sum_{\mathbf j}\sum_{\mathbf a}\sum_{s\geq1}\mathcal I_H(D)
 &\leq\int_D\mathcal V_{U\to Y}\mathcal V_{U\to U}^{\,k-1}
 \mathcal V_{Y\to U}\left(\frac{\one_Y}{|Y|}\right)(y)\,dy\\
 &\leq\frac{2r_0C}{|Y|(1-e^{-\gamma})}
 \int_D\mathcal V_{U\to Y}\mathcal V_{U\to U}^{\,k-1}
 \left(\frac{\one_U}{2r_0}\right)(y)\,dy.
 \end{aligned}
\end{equation}

We next estimate the last integral in \eqref{eq:record-composition}.
For $0\leq j\leq J_\eps$, Corollary~\ref{cor:binding-radius} gives
\[
 \delta_{m_j}>(\tau_j/C_0)^{1/\ell}\geq 2^{-j}r_0\geq 2^{-J_\eps}r_0.
\]
We prove by induction on $p$ that for $0\leq p\leq k-1$ and every $r\geq2^{-J_\eps}r_0$,
\begin{equation}\label{eq:composed-return-bound}
 \mathcal V_{U\to Y}\mathcal V_{U\to U}^{\,p}
 \left(\frac{\one_{B(c,r)}}{2r}\right)
 \leq 2^{-p}e^{-c_U}T\one_Y.
\end{equation}
For $p=0$, use \eqref{eq:y-entry-free} for $s=N_j+a$ with $a\geq0$ and
\eqref{eq:y-entry-binding} for $1\leq s<N_j$.
Since $N_j^{5/2}\leq(N_j+1)^{c_U}$ and $\sum_j q_j(r)\leq2$, we get
\[
 \mathcal V_{U\to Y}\left(\frac{\one_{B(c,r)}}{2r}\right)
 \leq e^{-c_U}C\sum_{j=0}^{J_\eps}q_j(r)
 \left[(J_Y+1)C_{U,Y}+\frac1{2r_0}\sum_{a\geq0}e^{-\gamma a}\right]\one_Y
 \leq e^{-c_U}T\one_Y.
\]
Suppose that \eqref{eq:composed-return-bound} holds for some $0\leq p<k-1$.
By \eqref{eq:binding-continue},
\[
 \mathcal V_{U\to U}\left(\frac{\one_{B(c,r)}}{2r}\right)
 \leq \frac{Ce^{-c_U}}{1-e^{-\gamma}}\sum_{j=0}^{J_\eps}q_j(r)
 \frac{N_j^{5/2}}{(N_j+1)^{c_U}}\frac{\one_{B(c,\delta_{m_j})}}{2\delta_{m_j}}
 \leq\frac14\sum_{j=0}^{J_\eps}q_j(r)\frac{\one_{B(c,\delta_{m_j})}}{2\delta_{m_j}}.
\]
Applying the positive operator $\mathcal V_{U\to Y}\mathcal V_{U\to U}^{\,p}$
and using the induction hypothesis with $r=\delta_{m_j}$ for each $0\leq j\leq J_\eps$, we obtain
\[
 \mathcal V_{U\to Y}\mathcal V_{U\to U}^{\,p+1}
 \left(\frac{\one_{B(c,r)}}{2r}\right)
 \leq\frac14\sum_{j=0}^{J_\eps}q_j(r)\,2^{-p}e^{-c_U}T\one_Y
 \leq 2^{-(p+1)}e^{-c_U}T\one_Y.
\]
Taking $p=k-1$ and $r=r_0$ in \eqref{eq:composed-return-bound}
and substituting into \eqref{eq:record-composition} gives
\begin{equation}\label{eq:long-fixed-k}
 \sum_{s_1\geq1}\sum_{\mathbf j}\sum_{\mathbf a}\sum_{s\geq1}\mathcal I_H(D)
 \leq\frac{2r_0C}{1-e^{-\gamma}}\,2^{-(k-1)}e^{-c_U}T m_Y(D)
 =2^{-k}r_0 T m_Y(D).
\end{equation}
By Tonelli's theorem, \eqref{eq:return-sum-order}, \eqref{eq:long-fixed-k}
and the estimate for $k=0$, we obtain
\begin{align*}
 &\int_{\{R_\eps<\infty\}}
 e^{-\mathcal C_{R_\eps}}\one_D(f_{\mathbf t}^{\,R_\eps}(x))\,d\Pp_{\eps,m_Y}\\*
 &=\sum_{k\geq0}\int_{\{R_\eps<\infty,\,\mathcal B_{R_\eps}=k\}}
 e^{-\mathcal C_{R_\eps}}\one_D(f_{\mathbf t}^{\,R_\eps}(x))\,d\Pp_{\eps,m_Y}\\*
 &\leq\left(\frac{C}{1-e^{-\gamma}}+r_0 T\sum_{k=1}^\infty2^{-k}\right)m_Y(D)
 =D_{U,Y}m_Y(D).\qedhere
\end{align*}
\end{proof}

\section{Free energy estimate}\label{sec:limit}

In this section we prove Proposition~\ref{prop:localgap}.
Fix $U$ and $Y$ satisfying \eqref{eq:U} and \eqref{eq:Y}, respectively.
Let $(\eps_k)$ be the sequence chosen in Subsection~\ref{sec:key-estimate},
so that $\eps_k\to0$ and $\mu_{\eps_k}\to\nu$ weakly.
Assume that $\nu(\partial U)=\nu(\partial Y)=0$.
If $\nu(Y)=0$, invariance of $\nu$ gives $\nu(S_Y)=0$, so
$G(\nu|_{S_Y})=0$ and \eqref{eq:localgap} holds trivially.
We may therefore assume that $\nu(Y)>0$.

Put $a_\eps=\mu_\eps(Y)$ and $a_0=\nu(Y)$. Then $a_{\eps_k}\to a_0>0$.
Throughout this section we write $\eps=\eps_k$ and take $k$ large enough
that $a_\eps>0$.

The following lemma is well-known and will be used several times.

\begin{lemma}[Kac's formula {\cite[Proposition~2.2.9(b)]{KU2023}}]\label{lem:kac}
Let $T:X\to X$ preserve a finite measure $\lambda$, and let $A\subset X$ be
measurable with $\lambda(A)>0$ and $\lambda(X\setminus\bigcup_{m\geq1}T^{-m}(A))=0$.
For $x\in A$, let $R_A(x)=\inf\{m\geq1:T^m(x)\in A\}$. Then for every
$\varphi\in L^1(\lambda)$,
\[
 \lambda(A)\int_A\sum_{j=0}^{R_A(x)-1}\varphi(T^j(x))\,d\hat\lambda_A(x)
 =\int_X\varphi\,d\lambda.
\]
\end{lemma}

Set $\pi_\eps=\hat\mu_{\eps,Y}$ and $\pi_0=\hat\nu_Y$. Recall that $\Pp_{\eps,m_Y}=m_Y\times\theta_\eps^{\mathbb N}$ and put
\[
 \Pp_\eps=\pi_\eps\times\theta_\eps^{\mathbb N}
 =\frac{1}{a_\eps}
   (\mu_\eps\times\theta_\eps^{\mathbb N})|_{Y\times\Omega_\eps}.
\]
For $(x,\mathbf t)\in Y\times\Omega_\eps$, let $R_\eps=R_\eps(x,\mathbf t)$
be the first return time to $Y$ defined in \eqref{eq:return}. Since $\mu_\eps(\partial Y)=0$, Proposition~\ref{prop:stationary} and the
Portmanteau theorem give, for $\operatorname{Leb}\times\theta_\eps^{\mathbb N}$-a.e.\
$(x,\mathbf t)\in I\times\Omega_\eps$,
\[
 \lim_{n\to\infty}\frac1n\sum_{j=0}^{n-1}\one_Y(f_{\mathbf t}^{\,j}(x))
 =\mu_\eps(Y)=a_\eps>0.
\]
Since $\Pp_\eps\ll\Pp_{\eps,m_Y}\ll\operatorname{Leb}\times\theta_\eps^{\mathbb N}$,
we have $R_\eps<\infty$ a.e.\ with respect to both $\Pp_{\eps,m_Y}$ and $\Pp_\eps$.
On $\{R_\eps<\infty\}$, the first return map of the skew product $F$ to
$Y\times\Omega_\eps$ is defined as
\[
 F^{R_\eps}(x,\mathbf t)=F^{R_\eps(x,\mathbf t)}(x,\mathbf t)
 =\bigl(f_{\mathbf t}^{\,R_\eps(x,\mathbf t)}(x),
        \sigma^{R_\eps(x,\mathbf t)}\mathbf t\bigr).
\]
Since $\mu_\eps\times\theta_\eps^{\mathbb N}$ is $F$-invariant and ergodic,
its normalized restriction $\Pp_\eps$ is $F^{R_\eps}$-invariant and ergodic.
For every Borel set $D\subset I$, applying Lemma~\ref{lem:kac} to $F$ with
$\varphi=1$ and $\varphi(x,\mathbf t)=\one_D(x)$ gives
\begin{equation}\label{eq:kacrandom}
 \int_{Y\times\Omega_\eps} R_\eps\,d\Pp_\eps=\frac1{a_\eps},\ 
 \mu_\eps(D)=a_\eps\int_{Y\times\Omega_\eps}\sum_{j=0}^{R_\eps-1}\one_D(f_{\mathbf t}^{\,j}(x))\,d\Pp_\eps.
\end{equation}

Fix an integer $L\geq1$. On $Y\times\Omega_\eps$, put
$S_\eps=\{R_\eps\leq L\}$ and $E_\eps=\{L<R_\eps<\infty\}$.
We suppress the dependence of $S_\eps$ and $E_\eps$ on $L$. Let
\[
 \mathcal A_L=\{*\}\cup\bigcup_{m=1}^L(\{m\}\times\{0,1\}^m).
\]
Define $\xi_{\eps,L}:\{R_\eps<\infty\}\to\mathcal A_L$ by
\[
 \xi_{\eps,L}(x,\mathbf t)=\begin{cases}
 \bigl(R_\eps,(\one_{\{f_{\mathbf t}^{\,j}(x)>c\}})_{0\leq j<R_\eps}\bigr)
   &(x,\mathbf t)\in S_\eps,\\
 * &(x,\mathbf t)\in E_\eps.
 \end{cases}
\]
The nonempty sets $\Xi_\alpha=\{\xi_{\eps,L}=\alpha\}$,
$\alpha\in\mathcal A_L$, form a finite partition $\mathcal P_{\eps,L}$
of $Y\times\Omega_\eps$ modulo $\Pp_\eps$-null sets.

Let $(X,\mathcal B,\lambda)$ be a probability space and
$T:X\to X$ a measure-preserving transformation.
Following \cite{Walters1982}, given a finite measurable partition $\mathcal P$ of $X$, write
\[
 H_\lambda(\mathcal P)=-\sum_{A\in\mathcal P}\lambda(A)\log\lambda(A),
 \ \mathcal P^{(n)}=\bigvee_{i=0}^{n-1}T^{-i}\mathcal P.
\]
Here $H_\lambda(\mathcal P)$ is the entropy of the partition $\mathcal P$
with $0\log0=0$. The entropy of $T$ with respect to $\mathcal P$ is defined as
\[
 h_\lambda(T,\mathcal P)
 =\lim_{n\to\infty}\frac1n H_\lambda(\mathcal P^{(n)})
 =\inf_{n\geq1}\frac1n H_\lambda(\mathcal P^{(n)}).
\]
For $n\geq1$ and $\alpha_0,\ldots,\alpha_{n-1}\in\mathcal A_L$, define the $n$-cylinder
\[
 [\alpha_0,\ldots,\alpha_{n-1}]_{\eps,L}
 =\bigcap_{i=0}^{n-1}(F^{R_\eps})^{-i}\Xi_{\alpha_i}.
\]
The nonempty $n$-cylinders form the partition $\mathcal P_{\eps,L}^{(n)}$ for $T=F^{R_\eps}$.

\begin{definition}
For $Y$, $L$ and $\eps$ as above,
we define the \emph{truncated random free energy} of $\mu_\eps$
associated with the first return map $F^{R_\eps}$ to
$Y\times\Omega_\eps$ by
\begin{equation}\label{eq:random-gap}
 G_{\eps,L}(Y)=a_\eps\Bigl[
 \int_{S_\eps}\log|Df_{\mathbf t}^{\,R_\eps}(x)|\,d\Pp_\eps
 -h_{\Pp_\eps}(F^{R_\eps},\mathcal P_{\eps,L})\Bigr].
\end{equation}
\end{definition}

By Lemma~\ref{lem:short-jacobian} below, the integral in \eqref{eq:random-gap} is finite for all sufficiently large $k$.

\begin{remark*}
The reason for the truncation in \eqref{eq:random-gap} is quite straightforward.
The map $f$ has very poor expansion properties along the orbit of the critical
value $v$. Indeed, since $f$ has no acip, $|Df^n(v)|$ does not tend to
infinity as $n\to\infty$ by \cite{BRSS2008}.

When a random orbit comes close to $c$, the derivative can be very small.
During the subsequent binding period of length $m$, the derivative along
the random orbit is comparable in absolute value to $|Df^m(v)|$ by
Lemma~\ref{lem:binding}. We thus have little control over the derivative
of the first return map for long returns.
We therefore restrict the integral in \eqref{eq:random-gap} to $S_\eps$.
\end{remark*}

\subsection{Truncated random free energy estimate}

\begin{lemma}\label{lem:short-jacobian}
There exists $\beta_{Y,L}>0$ such that for all sufficiently large $k$ and all $(x,\mathbf t)\in S_\eps$,
\begin{equation}\label{eq:short-jacobian}
 0<\beta_{Y,L}\leq |Df_{\mathbf t}^{\,R_\eps}(x)|\leq \max(1,\|Df\|_\infty)^L .
\end{equation}
\end{lemma}

\begin{proof}
The upper bound follows from the chain rule. For the lower bound, recall that
$S_\eps=\bigcup_{m=1}^L\{R_\eps=m\}$ and put $\delta=\dist(Y,P)>0$ by \eqref{eq:Y}.
For $1\leq m\leq L$, if $Df^m(x)=0$, then $f^j(x)=c$ for some $0\leq j<m$.
Hence $f^m(x)=f^{m-j}(c)\in P$, so $\dist(f^m(x),Y)\geq\delta$.
Thus $Df^m$ does not vanish on the compact set
$\{x\in I:\dist(f^m(x),Y)\leq\delta/2\}$.
Since $m$ takes only finitely many values, we can choose $\beta_{Y,L}>0$ such that
\[
 |Df^m(x)|\geq 2\beta_{Y,L}
 \ \text{whenever }\dist(f^m(x),Y)\leq\delta/2,\ 1\leq m\leq L.
\]
For $1\leq m\leq L$, $f_{\mathbf t}^{\,m}\to f^m$ in $C^1(I)$ uniformly over
$\mathbf t\in\Omega_\eps$ as $\eps\to0$. On $\{R_\eps=m\}$ we have
$f_{\mathbf t}^{\,m}(x)\in Y$, so for all sufficiently large $k$,
$\dist(f^m(x),Y)<\delta/2$ and $|Df_{\mathbf t}^{\,m}(x)|\geq \beta_{Y,L}$.
\end{proof}

To obtain a lower bound for $h_{\Pp_\eps}(F^{R_\eps},\mathcal P_{\eps,L})$,
we seek a weight $e^g$ such that, on each $\Xi_\alpha$, the distribution
of the return point under $e^g\,d\Pp_{\eps,m_Y}$ is dominated by $m_Y$.
For short returns we use a change of variables, and for long returns
we apply Proposition~\ref{prop:long}. Accordingly, we define
\[
 g(x,\mathbf t)=
 \begin{cases}
 \log|Df_{\mathbf t}^{\,R_\eps}(x)|, &(x,\mathbf t)\in S_\eps,\\
 -\mathcal C_{R_\eps}-\log D_{U,Y}, &(x,\mathbf t)\in E_\eps.
 \end{cases}
\]
By \eqref{eq:short-jacobian}, $g$ is bounded on $S_\eps$.
On $E_\eps$, we have $|g|\leq 2c_U R_\eps+\log D_{U,Y}$ by \eqref{eq:counts}.
Hence $g\in L^1(\Pp_\eps)$ by \eqref{eq:kacrandom}.

\begin{lemma}\label{lem:branch-domination}
Fix $Y$ and $L$ and take $k$ sufficiently large.
For each $\alpha\in\mathcal A_L$ and every Borel set $D\subset Y$,
\begin{equation}\label{eq:branch-domination}
 \int_{\Xi_\alpha}e^g\one_D(f_{\mathbf t}^{\,R_\eps}(x))\,d\Pp_{\eps,m_Y}\leq m_Y(D).
\end{equation}
For every $n\geq1$ and every $n$-cylinder $A=[\alpha_0,\ldots,\alpha_{n-1}]_{\eps,L}$,
\begin{equation}\label{eq:iterated-branch}
 \int_A\exp\left(\sum_{i=0}^{n-1}g\circ(F^{R_\eps})^i\right)\,d\Pp_{\eps,m_Y}\leq1.
\end{equation}
\end{lemma}

\begin{proof}
On $\Xi_*=E_\eps=\{L<R_\eps<\infty\}$, we have $e^g=e^{-\mathcal C_{R_\eps}}/D_{U,Y}$.
Since $E_\eps\subseteq\{R_\eps<\infty\}$, \eqref{eq:long} gives
\[
 \begin{aligned}
 \int_{\Xi_*}e^g\one_D(f_{\mathbf t}^{\,R_\eps}(x))\,d\Pp_{\eps,m_Y}
 &\leq\frac1{D_{U,Y}}\int_{\{R_\eps<\infty\}}
 e^{-\mathcal C_{R_\eps}}\one_D(f_{\mathbf t}^{\,R_\eps}(x))\,d\Pp_{\eps,m_Y}\\
 &\leq m_Y(D).
 \end{aligned}
\]
If $\alpha\ne *$, write $\alpha=(m,(\omega_j)_{0\leq j<m})$, where
$1\leq m\leq L$ and $\omega_j\in\{0,1\}$ for $0\leq j<m$.
Fix $\mathbf t\in\Omega_\eps$ and put
$\Xi_\alpha(\mathbf t)=\{x\in Y:(x,\mathbf t)\in \Xi_\alpha\}$.
Each $\omega_j$ specifies whether the orbit follows the left or right branch
of $f_{t_{j+1}}$. Since each branch is injective, the first return map
$x\mapsto f_{\mathbf t}^{\,m}(x)$ is injective on $\Xi_\alpha(\mathbf t)$.
Changing variables $y=f_{\mathbf t}^{\,m}(x)$ gives
\[
 \int_{\Xi_\alpha(\mathbf t)}\one_D(f_{\mathbf t}^{\,m}(x))
                  |Df_{\mathbf t}^{\,m}(x)|\,dm_Y(x)
 =\frac{|D\cap f_{\mathbf t}^{\,m}(\Xi_\alpha(\mathbf t))|}{|Y|}
 \leq m_Y(D).
\]
Since $e^g=|Df_{\mathbf t}^{\,m}|$ on $\Xi_\alpha$, integrating the above inequality
with respect to $\theta_\eps^m$ gives \eqref{eq:branch-domination}.

For any nonnegative Borel function $h$ on $Y\times\Omega_\eps$, put
\[
 \bar h(y)=\int_{\Omega_\eps}h(y,\mathbf t)\,d\theta_\eps^{\mathbb N}.
\]
Since $\one_{\Xi_\alpha\cap\{R_\eps=m\}}e^g$ depends only on $x,t_1,\ldots,t_m$,
integrating first in $t_{m+1},t_{m+2},\ldots$ by Tonelli's theorem gives
\[
 \begin{aligned}
 \int_{\Xi_\alpha}e^g(h\circ F^{R_\eps})\,d\Pp_{\eps,m_Y}
 &=\sum_{m\geq1}\int_{\Xi_\alpha\cap\{R_\eps=m\}}
     e^g h(f_{\mathbf t}^{\,m}(x),\sigma^m\mathbf t)\,d\Pp_{\eps,m_Y}\\
 &=\int_{\Xi_\alpha}e^g\bar h(f_{\mathbf t}^{\,R_\eps}(x))\,d\Pp_{\eps,m_Y}.
 \end{aligned}
\]
Approximating $\bar h$ from below by nonnegative simple functions and using
\eqref{eq:branch-domination}, we obtain
\[
 \int_{\Xi_\alpha}e^g(h\circ F^{R_\eps})\,d\Pp_{\eps,m_Y}
 \leq\int_Y\bar h\,dm_Y=\int_{Y\times\Omega_\eps}h\,d\Pp_{\eps,m_Y}.
\]
For $n=1$, \eqref{eq:iterated-branch} follows from \eqref{eq:branch-domination} with $D=Y$.
For $n\geq2$, let $A'=[\alpha_1,\ldots,\alpha_{n-1}]_{\eps,L}$.
Then $A=\Xi_{\alpha_0}\cap(F^{R_\eps})^{-1}A'$.
Set $h=\one_{A'}\exp(\sum_{i=0}^{n-2}g\circ(F^{R_\eps})^i)$. Then
\[
 \one_{\Xi_{\alpha_0}}e^g(h\circ F^{R_\eps})
 =\one_A\exp\left(\sum_{i=0}^{n-1}g\circ(F^{R_\eps})^i\right).
\]
Applying the preceding inequality with $\alpha=\alpha_0$ gives
\[
 \int_A\exp\left(\sum_{i=0}^{n-1}g\circ(F^{R_\eps})^i\right)\,d\Pp_{\eps,m_Y}
 \leq\int_{A'}\exp\left(\sum_{i=0}^{n-2}g\circ(F^{R_\eps})^i\right)\,d\Pp_{\eps,m_Y}\leq1,
\]
where the last inequality follows from the induction hypothesis.
\end{proof}

\begin{lemma}\label{lem:short}
For fixed $Y$ and $L$ and all sufficiently large $k$,
\[
 \int_{Y\times\Omega_\eps}g\,d\Pp_\eps
 \leq h_{\Pp_\eps}(F^{R_\eps},\mathcal P_{\eps,L}).
\]
\end{lemma}

\begin{proof}
To apply \eqref{eq:iterated-branch}, we first compare $\Pp_\eps$ with
$\Pp_{\eps,m_Y}$.
By Proposition~\ref{prop:stationary}, $\|\rho_\eps\|_\infty\leq L_0/(2\eps)$.
Since $\pi_\eps=\hat\mu_{\eps,Y}$,
\[
 d\Pp_\eps=\frac{|Y|}{a_\eps}\rho_\eps(x)\,d\Pp_{\eps,m_Y}
 \leq\frac{L_0|Y|}{2\eps a_\eps}\,d\Pp_{\eps,m_Y}.
\]
Thus, replacing $\Pp_{\eps,m_Y}$ by $\Pp_\eps$ in \eqref{eq:iterated-branch}
changes the upper bound from $1$ to $L_0|Y|/(2\eps a_\eps)$, independently of $n$.
For $A\in\mathcal P_{\eps,L}^{(n)}$ with $\Pp_\eps(A)>0$, we apply Jensen's
inequality with respect to the normalized measure $\Pp_\eps|_A/\Pp_\eps(A)$
and then use the above density bound and \eqref{eq:iterated-branch} to obtain
\[
 \begin{aligned}
 \int_A\sum_{i=0}^{n-1}g\circ(F^{R_\eps})^i\,d\Pp_\eps
 &\leq\Pp_\eps(A)\log\left(\frac1{\Pp_\eps(A)}
   \int_A\exp\left(\sum_{i=0}^{n-1}g\circ(F^{R_\eps})^i\right)\,d\Pp_\eps\right)\\
 &\leq\Pp_\eps(A)\log\frac{L_0|Y|}{2\eps a_\eps\Pp_\eps(A)}.
 \end{aligned}
\]
Summing over all such $A$ and using the $F^{R_\eps}$-invariance of $\Pp_\eps$, we obtain
\[
 \begin{aligned}
 &\int_{Y\times\Omega_\eps}g\,d\Pp_\eps
 =\frac1n\int_{Y\times\Omega_\eps}\sum_{i=0}^{n-1}g\circ(F^{R_\eps})^i\,d\Pp_\eps
 =\frac1n\sum_{A\in\mathcal P_{\eps,L}^{(n)}}\int_A\sum_{i=0}^{n-1}g\circ(F^{R_\eps})^i\,d\Pp_\eps\\
 &\leq\frac1n\sum_{A\in\mathcal P_{\eps,L}^{(n)},\,\Pp_\eps(A)>0}
 \Pp_\eps(A)\log\frac{L_0|Y|}{2\eps a_\eps\Pp_\eps(A)}
 =\frac1n H_{\Pp_\eps}(\mathcal P_{\eps,L}^{(n)})+\frac1n\log\frac{L_0|Y|}{2\eps a_\eps}.
 \end{aligned}
\]
Letting $n\to\infty$ for fixed $\eps$ and $L$ proves the lemma.
\end{proof}

By Lemma~\ref{lem:short} and the definition of $g$, we have
\[
 \begin{aligned}
 h_{\Pp_\eps}(F^{R_\eps},\mathcal P_{\eps,L})
 &\geq\int_{S_\eps}g\,d\Pp_\eps+\int_{E_\eps}g\,d\Pp_\eps\\
 &=\int_{S_\eps}\log|Df_{\mathbf t}^{\,R_\eps}(x)|\,d\Pp_\eps
 -\int_{E_\eps}\mathcal C_{R_\eps}\,d\Pp_\eps
 -\Pp_\eps(E_\eps)\log D_{U,Y}.
 \end{aligned}
\]
Multiplying by $a_\eps$ and using \eqref{eq:random-gap}, we obtain
\begin{equation}\label{eq:short}
 G_{\eps,L}(Y)
 \leq a_\eps\int_{E_\eps}\mathcal C_{R_\eps}\,d\Pp_\eps
       +a_\eps\Pp_\eps(E_\eps)\log D_{U,Y}.
\end{equation}

For each Borel set $D\subset I$, let $\Theta_{\eps,L}(D)$ denote the contribution
of returns with $L<R_\eps<\infty$ to the visit frequency of $D$. By \eqref{eq:kacrandom},
\begin{equation}\label{eq:Theta}
 \Theta_{\eps,L}(D)
 =a_\eps\int_{E_\eps}\sum_{j=0}^{R_\eps-1}\one_D(f_{\mathbf t}^{\,j}(x))\,d\Pp_\eps
 =\mu_\eps(D)-a_\eps\int_{S_\eps}\sum_{j=0}^{R_\eps-1}\one_D(f_{\mathbf t}^{\,j}(x))\,d\Pp_\eps.
\end{equation}

\begin{proposition}\label{prop:return}
For fixed $U,Y,L$ and all sufficiently large $k$,
\begin{equation}\label{eq:returnestimate}
 G_{\eps,L}(Y)
 \leq c_U\Phi\bigl(\Theta_{\eps,L}(U)\bigr)
       +\frac{\log D_{U,Y}}{L}.
\end{equation}
\end{proposition}

\begin{proof}
Put $q=\Theta_{\eps,L}(U)$. Using \eqref{eq:counts} and taking $D=U$ and $D=I$
in \eqref{eq:Theta}, we obtain
\[
 a_\eps\int_{E_\eps} \mathcal B_{R_\eps}\,d\Pp_\eps\leq\Theta_{\eps,L}(U)=q,\ 
 a_\eps\int_{E_\eps} R_\eps\,d\Pp_\eps=\Theta_{\eps,L}(I)\leq1.
\]
If $q=0$, then $\mathcal B_{R_\eps}=\mathcal C_{R_\eps}=0$ $\Pp_\eps$-a.e.\ on $E_\eps$.
Suppose $q>0$ and set $\varphi(t)=\log(1+t)$ for $t\geq0$.
Since $\varphi$ is concave, $\varphi(t)\leq\varphi(a)+\varphi'(a)(t-a)$ for all $a,t\geq0$.
Taking $a=\frac{1}{q}$ gives
\[
 \log(1+t)\leq\log\left(1+\frac{1}{q}\right)+\frac{qt-1}{1+q}\ \text{for }t\geq0.
\]
Since $\log\left(1+\frac{1}{q}\right)-\frac{1}{1+q}>0$, \eqref{eq:counts} gives
\[
 \begin{aligned}
 \sum_{i\in\mathcal J_{R_\eps}}\log(1+N_{j_i})
 &\leq\left(\log\left(1+\frac{1}{q}\right)-\frac{1}{1+q}\right)\#\mathcal J_{R_\eps}
       +\frac{q}{1+q}\sum_{i\in\mathcal J_{R_\eps}}N_{j_i}\\
 &\leq\left(\log\left(1+\frac{1}{q}\right)-\frac{1}{1+q}\right)\mathcal B_{R_\eps}
       +\frac{q}{1+q}R_\eps.
 \end{aligned}
\]
Integrating over $E_\eps$ yields
\[
 \begin{aligned}
 a_\eps\int_{E_\eps}\sum_{i\in\mathcal J_{R_\eps}}\log(1+N_{j_i})\,d\Pp_\eps
 &\leq q\left(\log\left(1+\frac{1}{q}\right)-\frac{1}{1+q}\right)+\frac{q}{1+q}\\
 &=q\log\left(1+\frac{1}{q}\right).
 \end{aligned}
\]
Thus \eqref{eq:cost} gives, for $q>0$,
\[
 \begin{aligned}
 a_\eps\int_{E_\eps}\mathcal C_{R_\eps}\,d\Pp_\eps
 &=c_U\Bigl(a_\eps\int_{E_\eps} \mathcal B_{R_\eps}\,d\Pp_\eps
   +a_\eps\int_{E_\eps}\sum_{i\in\mathcal J_{R_\eps}}\log(1+N_{j_i})\,d\Pp_\eps\Bigr)\\
 &\leq c_U\left(q+q\log\left(1+\frac{1}{q}\right)\right)=c_U\Phi(q).
 \end{aligned}
\]
The bound also holds for $q=0$. Since $R_\eps>L$ on $E_\eps$ and $D_{U,Y}\geq1$,
\begin{equation}\label{eq:remainder}
 a_\eps\Pp_\eps(E_\eps)\log D_{U,Y}
 \leq\frac{\log D_{U,Y}}{L}\,a_\eps\int_{E_\eps} R_\eps\,d\Pp_\eps
 \leq\frac{\log D_{U,Y}}{L}.
\end{equation}
Substituting the bound for $a_\eps\int_{E_\eps}\mathcal C_{R_\eps}\,d\Pp_\eps$ and \eqref{eq:remainder} into \eqref{eq:short} gives \eqref{eq:returnestimate}.
\end{proof}

\subsection{Zero-noise limits}

Recall that $\pi_\eps=\hat\mu_{\eps,Y}$ and $\pi_0=\hat\nu_Y$.
Since $\mu_\eps\to\nu$ weakly and $\nu(\partial Y)=0$,
$\pi_\eps\to\pi_0$ weakly.

For $x\in Y$, let $R_0(x)=\inf\{m\geq1:f^m(x)\in Y\}$.
Since $\nu$ is $f$-invariant and $\pi_0=\nu|_Y/\nu(Y)$, Poincar\'e's recurrence
theorem implies that $\pi_0$-a.e.\ $x\in Y$ returns to $Y$ infinitely often.
Since $\nu(f^{-j}(\partial Y))=\nu(\partial Y)=0$ for all
$j\geq0$, almost every such orbit avoids $\partial Y$. Thus $R_0$ is finite
and locally constant at $\pi_0$-a.e.\ $x\in Y$.

The first return map $F_Y(x)=f^{R_0(x)}(x)$ preserves $\pi_0$.
Define $\xi_{0,L}:\{R_0<\infty\}\to\mathcal A_L$ by
\[
 \xi_{0,L}(x)=\begin{cases}
 \bigl(R_0(x),(\one_{\{f^j(x)>c\}})_{0\leq j<R_0(x)}\bigr)
   & R_0(x)\leq L,\\
 * & L<R_0(x)<\infty.
 \end{cases}
\]
For $n\geq1$ and $\alpha_0,\ldots,\alpha_{n-1}\in\mathcal A_L$,
define the $n$-cylinder
\[
 [\alpha_0,\ldots,\alpha_{n-1}]_{0,L}
 =\bigcap_{i=0}^{n-1}F_Y^{-i}\{\xi_{0,L}=\alpha_i\}.
\]
Let $\mathcal P_{0,L}$ be the partition into nonempty $1$-cylinders modulo $\pi_0$-null sets.
The nonempty $n$-cylinders form $\mathcal P_{0,L}^{(n)}=\bigvee_{i=0}^{n-1}F_Y^{-i}\mathcal P_{0,L}$.

For $L\geq1$ and each Borel set $D\subset I$, define
\begin{equation}\label{eq:Theta0}
 \Theta_{0,L}(D)
 =\nu(D)-a_0\int_{\{R_0\leq L\}}
      \sum_{j=0}^{R_0(x)-1}\one_D(f^j(x))\,d\pi_0(x).
\end{equation}
Recall that $\nu|_{S_Y}$ is $f$-invariant. Since $Y\subset S_Y$, its normalized
restriction to $Y$ is $\pi_0$.
Applying Lemma~\ref{lem:kac} to $f$ with $\nu|_{S_Y}$ gives
\[
 a_0\int_Y R_0\,d\pi_0=\nu(S_Y),
 \ a_0\int_Y\sum_{j=0}^{R_0(x)-1}\one_D(f^j(x))\,d\pi_0(x)=\nu(D\cap S_Y).
\]
By \eqref{eq:Theta0} and monotone convergence,
$\nu(D)-\Theta_{0,L}(D)\uparrow\nu(D\cap S_Y)$ as $L\to\infty$.
Hence for every Borel set $D\subset I$,
\begin{equation}\label{eq:theta-decrease}
 0\leq\Theta_{0,L+1}(D)\leq\Theta_{0,L}(D)\leq\nu(D),\
 \Theta_{0,L}(D)\downarrow\nu(D\setminus S_Y)\ \text{as }L\to\infty.
\end{equation}

\begin{lemma}
Fix $L\geq1$. As $\eps=\eps_k\to0$,
\begin{align}
 a_\eps\int_{S_\eps}\log|Df_{\mathbf t}^{\,R_\eps}(x)|\,d\Pp_\eps
 &\longrightarrow
 a_0\int_{\{R_0\leq L\}}\log|DF_Y|\,d\pi_0,\label{eq:jaclimit}\\
 \Theta_{\eps,L}&\to\Theta_{0,L}
  \ \text{weakly},\label{eq:thetalimit}\\
 \limsup_{\eps\to0}h_{\Pp_\eps}(F^{R_\eps},\mathcal P_{\eps,L})
 &\leq h_{\pi_0}(F_Y,\mathcal P_{0,L})\leq h_{\pi_0}(F_Y).\label{eq:entropylimit}
\end{align}
\end{lemma}

\begin{proof}
Choose $\eta=\eps_{k_0}$ with $k_0$ sufficiently large so that \eqref{eq:short-jacobian} holds on $S_\eta=\{R_\eta\leq L\}$.
For $\eps\leq\eta$, we regard $\Pp_\eps$ as a probability measure on $Y\times\Omega_\eta$.
Since $\pi_\eps\to\pi_0$ and $\theta_\eps^{\mathbb N}\to\delta_{\mathbf 0}$ weakly, we have
\[
 \Pp_\eps=\pi_\eps\times\theta_\eps^{\mathbb N}
 \xrightarrow{\eps\to0}\pi_0\times\delta_{\mathbf 0}\ \text{weakly on }Y\times\Omega_\eta.
\]
By \eqref{eq:return}, $R_\eps=R_\eta|_{Y\times\Omega_\eps}$.

For $\pi_0$-a.e.\ $x\in Y$, the orbit of $x$ returns to $Y$ infinitely often and avoids $\partial Y$.
It also avoids $c$, since $c\in P$, $f(P)\subset P$ and $Y\cap P=\varnothing$.
Fix such an $x$. For every integer $M\geq1$, continuity gives, for $(x',\mathbf t)\in Y\times\Omega_\eta$
sufficiently close to $(x,\mathbf 0)$ in the product topology and all $0\leq j\leq M$,
\begin{equation}\label{eq:finite-itinerary}
 \one_Y(f_{\mathbf t}^{\,j}(x'))=\one_Y(f^j(x)),\
 \one_{\{f_{\mathbf t}^{\,j}(x')>c\}}=\one_{\{f^j(x)>c\}}.
\end{equation}

\emph{Proof of \eqref{eq:jaclimit} and \eqref{eq:thetalimit}.}
Taking $M=L$ in \eqref{eq:finite-itinerary}, we have $R_\eta(x',\mathbf t)=m$ if and only if $R_0(x)=m$ for $1\leq m\leq L$.
Hence, for every $\varphi\in C(I)$, the functions
\[
 \one_{S_\eta}\log|Df_{\mathbf t}^{\,R_\eta}(x')|,\
 \one_{S_\eta}\sum_{j=0}^{R_\eta-1}\varphi(f_{\mathbf t}^{\,j}(x')),
\]
defined to be zero outside $S_\eta$, are continuous at $(x,\mathbf 0)$ and hence
$(\pi_0\times\delta_{\mathbf 0})$-a.e. They are bounded by \eqref{eq:short-jacobian} and the continuity of $\varphi$.

Applying the Portmanteau theorem to these two functions and using $a_\eps\to a_0$,
$\mu_\eps\to\nu$ weakly, \eqref{eq:Theta} and \eqref{eq:Theta0}, we obtain
\eqref{eq:jaclimit} and \eqref{eq:thetalimit}, respectively.

\emph{Proof of \eqref{eq:entropylimit}.} Fix $n\geq1$ and take $M=\sum_{i=0}^{n-1}R_0(F_Y^i(x))$. By \eqref{eq:finite-itinerary} and the definition of $\xi_{\eta,L}$,
for every $\boldsymbol\alpha=(\alpha_0,\ldots,\alpha_{n-1})$ with $\alpha_i\in\mathcal A_L$,
$0\leq i<n$, we have near $(x,\mathbf 0)$
\[
 \one_{[\boldsymbol\alpha]_{\eta,L}}(x',\mathbf t)
 =\one_{[\boldsymbol\alpha]_{\eta,L}}(x,\mathbf 0)
 =\one_{[\boldsymbol\alpha]_{0,L}}(x).
\]
Thus $\one_{[\boldsymbol\alpha]_{\eta,L}}$ is continuous $(\pi_0\times\delta_{\mathbf 0})$-a.e.
Since $[\boldsymbol\alpha]_{\eps,L}=[\boldsymbol\alpha]_{\eta,L}\cap(Y\times\Omega_\eps)$,
the Portmanteau theorem gives
\[
 \Pp_\eps([\boldsymbol\alpha]_{\eps,L})=\Pp_\eps([\boldsymbol\alpha]_{\eta,L})
 \xrightarrow{\eps\to0}\pi_0([\boldsymbol\alpha]_{0,L}).
\]
Since $\mathcal A_L$ is finite and $\lim_{t\to0^+}t\log t=0$, we have
\[
 H_{\Pp_\eps}(\mathcal P_{\eps,L}^{(n)})
 \xrightarrow{\eps\to0}H_{\pi_0}(\mathcal P_{0,L}^{(n)}).
\]
By the definition of entropy, for every $n\geq1$,
\[
 \limsup_{\eps\to0}h_{\Pp_\eps}(F^{R_\eps},\mathcal P_{\eps,L})
 \leq\lim_{\eps\to0}\frac1n H_{\Pp_\eps}(\mathcal P_{\eps,L}^{(n)})
 =\frac1n H_{\pi_0}(\mathcal P_{0,L}^{(n)}).
\]
Taking the infimum over $n\geq1$ gives \eqref{eq:entropylimit}.
\end{proof}

Recall that $\psi(x)=\log|Df(x)|$, with $\psi(c)=-\infty$.

\begin{lemma}[Abramov's formula]

We have $\log|DF_Y|\in L^1(\pi_0)$ and
\begin{equation}\label{eq:abramov}
 a_0\int_Y\log|DF_Y|\,d\pi_0=\int_{S_Y}\psi\,d\nu, \ 
 a_0h_{\pi_0}(F_Y)=\nu(S_Y)\,h_{\hat\nu_{S_Y}}(f).
\end{equation}
\end{lemma}

\begin{proof}
Recall from Subsection~\ref{sec:physical-measure} that $\psi\in L^1(\nu)$. The chain rule gives
\[
 \log|DF_Y(x)|=\sum_{j=0}^{R_0(x)-1}\psi(f^j(x))\ \text{for }\pi_0\text{-a.e. }x.
\]
Applying Lemma~\ref{lem:kac} to $\psi$ with respect to $\nu|_{S_Y}$
gives $\log|DF_Y|\in L^1(\pi_0)$ and the first identity in \eqref{eq:abramov}.
Since $\bigcup_{m\geq1}f^{-m}(Y)=S_Y$ modulo $\nu$,
Abramov's formula~\cite[Theorem~2.2(b)]{SilvaThieullen1995} applies to $f$
with the finite invariant measure $\nu|_{S_Y}$ and first-return set $Y$.
The normalized measures on $S_Y$ and $Y$ are $\hat\nu_{S_Y}$ and $\pi_0$,
respectively, giving the second identity in \eqref{eq:abramov}.
\end{proof}

\begin{proof}[Proof of Proposition~\ref{prop:localgap}]
Fix $L$. Since $\Theta_{0,L}(\partial U)\leq\nu(\partial U)=0$
by \eqref{eq:theta-decrease} and the choice of $U$, \eqref{eq:thetalimit}
gives $\Theta_{\eps,L}(U)\to\Theta_{0,L}(U)$. Thus
\[
 \begin{aligned}
 a_0\Bigl[\int_{\{R_0\leq L\}}\log|DF_Y|\,d\pi_0
 -h_{\pi_0}(F_Y)\Bigr]
 &\leq\liminf_{\eps\to0}G_{\eps,L}(Y)\\
 &\leq c_U\Phi(\Theta_{0,L}(U))
 +\frac{\log D_{U,Y}}{L}.
 \end{aligned}
\]
The first inequality follows from \eqref{eq:random-gap}, \eqref{eq:jaclimit},
\eqref{eq:entropylimit} and $a_\eps\to a_0$.
The second follows from Proposition~\ref{prop:return} and the continuity of $\Phi$.
By \eqref{eq:abramov} and the definition of $G$ on finite measures,
\[
 \begin{aligned}
 G(\nu|_{S_Y})&=\int_{S_Y}\psi\,d\nu-\nu(S_Y)h_{\hat\nu_{S_Y}}(f)\\
 &=a_0\left(\int_Y\log|DF_Y|\,d\pi_0-h_{\pi_0}(F_Y)\right).
 \end{aligned}
\]
Letting $L\to\infty$ now gives \eqref{eq:localgap} by dominated convergence,
\eqref{eq:theta-decrease} and continuity of $\Phi$.
\end{proof}

\section{Hofbauer--Keller constructions}\label{sec:HK}

Throughout this section, fix $\ell>1$ and write $f=f_\lambda$
with $\tfrac12<\lambda\leq1$. The critical point $c=\tfrac12$
is non-flat of order $\ell$.

We use the construction of Hofbauer and Keller~\cite{HK1990CMP,HK1990} to obtain maps with a recurrent
critical point and no acip. Their construction leaves some freedom in the choice
of the kneading map. We use this freedom to prescribe the dynamics on the
support of the physical measure.

\subsection{Kneading theory}\label{sec:HKkneading}

We first recall some basic facts of kneading theory for unimodal maps,
following Bruin~\cite{Bruin1995Kneading}.
The \emph{kneading invariant} of $f$ is the itinerary $\mathbf e=e_1e_2\cdots$
of the critical point $c$, given for $j\geq1$ by
\[
 e_j=
 \begin{cases}
 0, & f^j(c)<c,\\
 C, & f^j(c)=c,\\
 1, & f^j(c)>c.
 \end{cases}
\]
The \emph{cutting times} are defined recursively by
\begin{equation}\label{eq:cutting-times}
 S_0=1,\
 S_k=\inf\{n>S_{k-1}:e_n\ne e_{n-S_{k-1}}\}\ \text{for }k\geq1\text{ with }S_{k-1}<\infty,
\end{equation}
with the convention that $\inf\varnothing=\infty$.
The difference between two consecutive finite cutting times is again a cutting time.
When all $S_k$ are finite, the \emph{kneading map}
$Q:\mathbb N_0\to\mathbb N_0$ is defined by
\begin{equation}\label{eq:cutting}
 Q(0)=0,\ S_{Q(k)}=S_k-S_{k-1}\ \text{for }k\geq1.
\end{equation}
If in addition $c$ is nonperiodic, then \eqref{eq:cutting-times} and \eqref{eq:cutting} give
\[
 e_1=1,\ e_{S_{k-1}+1}\cdots e_{S_k}=(e_1\cdots e_{S_{Q(k)}})',\ k\geq1,
\]
where $W'=u_1\cdots u_{m-1}(1-u_m)$ for a binary word $W=u_1\cdots u_m$ of length $m\geq1$.

A map $Q$ is called an \emph{admissible kneading map} if there exists
a unimodal map having $Q$ as its kneading map.

\begin{proposition}[Bruin]\label{prop:kneading}
\leavevmode
\begin{enumerate}
\item
Let $Q:\mathbb N_0\to\mathbb N_0$ satisfy $Q(0)=0$
and $Q(k)<k$ for all $k\geq1$. Then $Q$ is admissible if and only if for all $k \geq 1$
\begin{equation}\label{eq:admissibility}
 (Q(k+j))_{j\geq1}\succeq
 (Q(Q(Q(k))+j))_{j\geq1},
\end{equation}
where $\succeq$ denotes lexicographic order~\cite[Lemma~2.2]{Bruin1998Absorbing}.
\item\label{item:bruin-renorm}
If $f$ is renormalizable and has no periodic attractor,
then there exists $k\geq1$ such that
$Q(j)\geq k$ for all $j>k$~\cite[Lemma~2.3]{Bruin1998Absorbing}.
\item\label{item:bruin-recurrent}
If $f$ has no periodic attractor and $Q$ is unbounded,
then $c$ is recurrent~\cite[Lemmas~4--5]{Bruin1995Kneading}.
\end{enumerate}
\end{proposition}

We recall two definitions from Hofbauer and Keller~\cite{HK1990}.
A sequence of integers
\begin{equation}
 \mathscr F=(0=V_0<U_1<V_1<U_2<V_2<\cdots)
\end{equation}
is called a \emph{frame} provided that
\begin{equation}\label{eq:framegrowth}
 U_{n+1}\geq n2^{n+V_n} \ \text{and}\  V_n\geq n^2 2^{U_n}
 \ \text{for }n\geq1.
\end{equation}
For each frame $\mathscr F$, put $L_n=U_{n+1}-V_n$ for $n\geq1$.
The \emph{skeleton} $\mathscr S(\mathscr F)$ of $\mathscr F$ is the set
of all admissible kneading maps $Q$ satisfying
\begin{equation}\label{eq:skeleton}
 Q(j)=U_n \ (U_n<j\leq V_n) \ \text{and}\  Q(U_{n+1})<U_n
 \ \text{for }n\geq1.
\end{equation}

\begin{sectiontheorem}\label{thm:HKframe}
For each integer $N\geq1$, there are uncountably many frames $\mathscr F$
with $U_1\geq N+1$ such that every $Q\in\mathscr S(\mathscr F)$ is realized
by some $f_\lambda\in\mathscr U$, $\tfrac12<\lambda<1$, satisfying
conditions \textup{(1)} and \textup{(2)} of Theorem~\ref{thm:main}.
\end{sectiontheorem}

\begin{proof}
For the quadratic family, Hofbauer and Keller~\cite[Theorem~4 and Proposition~1(i)]{HK1990CMP}
showed that these frames can be chosen so that every $Q\in\mathscr S(\mathscr F)$
has a realization with no ergodic acip of positive entropy.
For each fixed $\ell>1$, their proof also applies to the family $f_\lambda$.

Fix one of these frames $\mathscr F$. For $Q\in\mathscr S(\mathscr F)$,
choose a realization $f=f_\lambda$ as above.
By \eqref{eq:skeleton}, $Q$ is unbounded and hence the kneading invariant $\mathbf e$ is not eventually
periodic~\cite[(2.10)]{HK1990CMP}.
Moreover, $\mathbf e$ is binary.
By Singer's theorem~\cite[Chapter~II, Theorem~6.1]{dMvS1993}, all periodic orbits are repelling.
Thus $f\in\mathscr U$. By Proposition~\ref{prop:kneading}\ref{item:bruin-recurrent}, $c$ is recurrent.
By the results of Blokh and Lyubich~\cite{BL1991} in the form given in
\cite[Chapter~V, Theorem~1.2 and Exercise~1.4]{dMvS1993}, any acip of $f$ would
be ergodic and have positive entropy, contrary to the choice of $f$. So $f$ has no acip.
\end{proof}

Fix a frame $\mathscr F$ given by Theorem~\ref{thm:HKframe} with $U_1\geq4$.
Let $\mathbf a=a_1a_2\cdots$ be a binary sequence starting with $1$ and
containing no block $0^{U_1-1}$. We modify the construction of Hofbauer
and Keller~\cite[(12)--(13)]{HK1990} by taking $Q(V_n+1),\ldots,Q(U_{n+1})$
to be the first $L_n$ symbols of $\mathbf a$ for each $n\geq1$.
More precisely, we set
\begin{equation}\label{eq:Q}
 Q(k)=
 \begin{cases}
 0, & 0\leq k\leq U_1,\\
 U_n, & U_n<k\leq V_n,\\
 a_{k-V_n}, & V_n<k\leq U_{n+1},
 \end{cases}
 \ n\geq1.
\end{equation}

\begin{lemma}\label{lem:admissibleQ}
The map $Q$ in \eqref{eq:Q} belongs to $\mathscr S(\mathscr F)$.
\end{lemma}

\begin{proof}
First note that $Q(k)<k$ for $k\geq1$ and $Q(U_{n+1})\leq1<U_n$
for $n\geq1$. Thus \eqref{eq:skeleton} holds and it remains to show that $Q$ is admissible.

If $1\leq k\leq U_1$, then $Q(Q(k))=0$ and
\[
 (Q(k+j))_{j\geq1}=(\underbrace{0,\ldots,0}_{U_1-k},U_1,\ldots)\succ(\underbrace{0,\ldots,0}_{U_1},U_1,\ldots)=(Q(j))_{j\geq1}.
\]

If $k>U_1$, then $Q(k)\in\{0,1,U_1,U_2,\ldots\}$ and
$Q(U_n)\in\{0,1\}$, so $Q(Q(k))\in\{0,1\}$.
Since $\mathbf a$ contains no block $0^{U_1-1}$, neither does
$(Q(j))_{j>U_1}$.
Hence $m=\min\{j\geq1:Q(k+j)>0\}$ satisfies $m\leq U_1-1\leq U_1-Q(Q(k))$, and
\[
 (Q(k+j))_{j\geq1}=(\underbrace{0,\ldots,0}_{m-1},Q(k+m),\ldots)
 \succ(\underbrace{0,\ldots,0}_{U_1-Q(Q(k))},U_1,\ldots)=(Q(Q(Q(k))+j))_{j\geq1}.
\]
Thus \eqref{eq:admissibility} holds in both cases, this finishes the proof.
\end{proof}

For the fixed sequence $\mathbf a$, let $Q$ be as in \eqref{eq:Q}.
Let $\mathbf e$ be the kneading invariant corresponding to $Q$.
For each $n\geq1$, put
\[
 \mathsf E_n=e_1\cdots e_{S_{U_n}}.
\]
Since $Q(k)=0$ for $1\leq k\leq U_1$, we have $S_k=k+1$
for these $k$. By \eqref{eq:cutting-times}, $e_2=\cdots=e_{U_1+1}=0$ and thus $\mathsf E_1=10^{U_1}$. In particular, $(e_1)'=0$ and $(e_1e_2)'=11$.

Let $\{0,1\}^*$ denote the set of finite binary words, including the empty word.
Define the {\it morphism} $\vartheta:\{0,1\}^*\to\{0,1\}^*$ by
\begin{equation}\label{eq:theta}
 \vartheta(0)=0,\ \vartheta(1)=11,\ \vartheta(uv)=\vartheta(u)\vartheta(v)
 \ \text{for }u,v\in\{0,1\}^*.
\end{equation}
For $\mathbf u=u_1u_2\cdots\in\{0,1\}^{\mathbb N}$, define
$\vartheta(\mathbf u)=\vartheta(u_1)\vartheta(u_2)\cdots\in\{0,1\}^{\mathbb N}$.
Write
\[
 \mathbf w=w_1w_2\cdots=\vartheta(\mathbf a),\ \mathsf W_n=\vartheta(a_1\cdots a_{L_n}).
\]
Then $\mathsf W_n$ is a prefix of $\mathbf w$ of length at least $L_n$.

By \eqref{eq:Q} and \eqref{eq:theta}, for each $n\geq1$,
\[
 e_{S_{k-1}+1}\cdots e_{S_k}
 =(e_1\cdots e_{S_{Q(k)}})'
 =
 \begin{cases}
 \mathsf E'_n, & U_n<k\leq V_n,\\
 \vartheta(a_{k-V_n}), & V_n<k\leq U_{n+1}.
 \end{cases}
\]
Concatenating these words in increasing order of $k$ gives
\[
 \begin{aligned}
 e_{S_{U_n}+1}\cdots e_{S_{V_n}}
 &=\underbrace{\mathsf E'_n\cdots \mathsf E'_n}_{V_n-U_n}=(\mathsf E'_n)^{V_n-U_n},\\
 e_{S_{V_n}+1}\cdots e_{S_{U_{n+1}}}
 &=\vartheta(a_1)\cdots\vartheta(a_{L_n})=\mathsf W_n.
 \end{aligned}
\]
Consequently,
\begin{equation}\label{eq:word}
 \mathsf E_{n+1}=\mathsf E_n(\mathsf E'_n)^{V_n-U_n}\mathsf W_n.
\end{equation}
Since $Q(k)=U_n$ for $U_n<k\leq V_n$, \eqref{eq:cutting} gives
\[
 S_{V_n}=S_{U_n}+\sum_{k=U_n+1}^{V_n}S_{Q(k)}=(V_n-U_n+1)S_{U_n}.
\]

\subsection{Invariant measures on the postcritical set}

Let $\mathbf a$, $Q$, $\mathbf e$ and $\mathbf w$ be as in
Subsection~\ref{sec:HKkneading}.

We also use $\sigma$ to denote the left shift on $\{0,1\}^{\mathbb N}$.
For a subshift $X\subset\{0,1\}^{\mathbb N}$ and a binary word
$u=u_1\cdots u_r$ of length $|u|=r\geq1$, denote its cylinder in $X$ by
$[u]_X=\{\mathbf z\in X:z_1\cdots z_r=u\}$.

An infinite binary word $\mathbf z=z_1z_2\cdots\in\{0,1\}^{\mathbb N}$ is called
\emph{uniformly recurrent} if for each finite binary word $u$ occurring
in $\mathbf z$ there exists an integer $L\geq1$ such that every factor of $\mathbf z$
of length $L$ contains $u$, see \cite{FM2010}.

For each $r\geq1$, let $p_r$ be a probability distribution on $\{0,1\}^r$.
Thus, for each $u\in\{0,1\}^r$,
\[
 p_r(u)\geq0 \mbox{ and }\sum_{v\in\{0,1\}^r}p_r(v)=1.
\]
We say that $\mathbf z$ has \emph{uniform word frequencies} $(p_r)_{r\geq1}$
if, for every $r\geq1$ and $u\in\{0,1\}^r$,
\begin{equation}\label{eq:banach}
 \lim_{T\to\infty}\sup_{s\geq0}
 \left|\frac1T\#\{s<j\leq s+T:z_j\cdots z_{j+r-1}=u\}-p_r(u)\right|=0.
\end{equation}
Here $s\geq0$ and $T\geq1$ are integers. See \cite[Definition~7.1.6]{FM2010}.

Let $Z=\overline{\{\sigma^j\mathbf e:j\geq0\}}$ be the shift orbit closure of $\mathbf e$.

\begin{lemma}\label{lem:windows}
Suppose that $\mathbf w$ has uniform word frequencies $(p_r)_{r\geq1}$.
Then $\mathbf e$ has the same uniform word frequencies.
Moreover, $\sigma$ has a unique invariant probability measure $\eta$ on $Z$,
and $\eta([u]_Z)=p_r(u)$ for every $r\geq1$ and $u\in\{0,1\}^r$.
If, in addition, $\mathbf w$ is uniformly recurrent, then
\[
 \supp\eta=\overline{\{\sigma^j\mathbf w:j\geq0\}}.
\]
\end{lemma}

\begin{proof}
For $n\geq1$, write $l_n=|\mathsf E_n|=S_{U_n}$.
Since $Q(k)<k$ for $k\geq1$, \eqref{eq:cutting} gives
$S_{k-1}+1\leq S_k\leq2S_{k-1}$, hence $k+1\leq S_k\leq2^k$.
By \eqref{eq:framegrowth} and \eqref{eq:word},
\begin{equation}\label{eq:worddensity}
 0\leq\frac{l_{n+1}-|\mathsf W_n|}{l_{n+1}}
 =\frac{S_{V_n}}{S_{U_{n+1}}}
 \leq\frac{2^{V_n}}{U_{n+1}+1}
 \leq\frac1{n2^n}\longrightarrow0\ \text{as }n\to\infty.
\end{equation}

Fix $r\geq1$, $u\in\{0,1\}^r$ and $0<\delta<1$.
For a finite set $J\subset\mathbb N$, let $\operatorname{Card}J$ denote its cardinality.
By the uniform word frequencies of $\mathbf w$, there exists
$T_0\geq1$ such that for every finite integer interval $J\subset\mathbb N$,
\[
 \Bigl|\#\{t\in J:w_t\cdots w_{t+r-1}=u\}-p_r(u)\operatorname{Card}J\Bigr|
 \leq\begin{cases}
 \delta\operatorname{Card}J, & \operatorname{Card}J\geq T_0,\\
 \operatorname{Card}J, & \operatorname{Card}J<T_0
 \end{cases}
 \leq\delta\operatorname{Card}J+T_0.
\]

Fix $n\geq1$ with $l_n\geq r$. For $s\geq0$ and $T\geq T_0$, choose $k>n+1$ with
$l_k\geq s+T+r-1$, so that $\mathsf E_k$ contains $e_{s+1}\cdots e_{s+T+r-1}$.
By \eqref{eq:word},
\[
 \mathsf E_k=\mathsf E_{k-1}(\mathsf E'_{k-1})^{V_{k-1}-U_{k-1}}\mathsf W_{k-1},\
 \mathsf E'_k=\mathsf E_{k-1}(\mathsf E'_{k-1})^{V_{k-1}-U_{k-1}}\mathsf W'_{k-1}.
\]
By successive substitution down to $\mathsf E_{n+1}$ and $\mathsf E'_{n+1}$, we decompose
$\mathsf E_k$ into blocks of the form
\[
 \mathsf E_{n+1},\ \mathsf E'_{n+1},\ \mathsf W_j,\ \mathsf W'_j\ \text{for }n<j<k.
\]
For $j\geq n$, \eqref{eq:worddensity} gives $S_{V_j}/l_{j+1}\leq1/(j2^j)\leq1/2$, so
\[
 |\mathsf W_j|=l_{j+1}-S_{V_j}\geq S_{V_j}=(V_j-U_j+1)l_j\geq l_j.
\]
Thus each block has length at least $l_{n+1}$.

In the above decomposition of $\mathsf E_k$, let $B_1,\ldots,B_M$ denote, from left
to right, the blocks that contain at least one of the positions
$s+1,\ldots,s+T$ in $\mathbf e$.
Since only $B_1$ and $B_M$ may extend beyond $[s+1,s+T]$, we have
$(M-2)l_{n+1}\leq T$ and hence $M\leq T/l_{n+1}+2$.

For $1\leq i\leq M$, let $J_i$ be the set of positions in
$\{s+1,\ldots,s+T\}$ that belong to $B_i$.
We estimate the number of occurrences of $u$ starting in $J_i$.

If $B_i=\mathsf W_j$ for some $n<j<k$, then $B_i$ is a prefix of $\mathbf w$.
Since at most $r-1$ length-$r$ factors starting in $J_i$ extend beyond $B_i$,
the above word frequency estimate gives
\[
 \Bigl|\#\{t\in J_i:e_t\cdots e_{t+r-1}=u\}-p_r(u)\operatorname{Card}J_i\Bigr|
 \leq\delta\operatorname{Card}J_i+T_0+r-1.
\]
If $B_i=\mathsf W'_j$, only the last length-$r$ factor contained in the block
changes, adding at most $1$ to the bound.

For $B_i=\mathsf E_{n+1}$ or $\mathsf E'_{n+1}$, apply these bounds to $\mathsf W_n$ or
$\mathsf W'_n$, respectively. By~\eqref{eq:word}, the first $S_{V_n}$ positions
contribute at most $S_{V_n}$. Thus in all cases,
\[
 \Bigl|\#\{t\in J_i:e_t\cdots e_{t+r-1}=u\}-p_r(u)\operatorname{Card}J_i\Bigr|
 \leq\delta\operatorname{Card}J_i+T_0+1+(r-1)+S_{V_n}.
\]

Since $J_1,\ldots,J_M$ partition $\{s+1,\ldots,s+T\}$ and
$\sum_{i=1}^M\operatorname{Card}J_i=T$, summing gives
\[
 \Bigl|\#\{s<t\leq s+T:e_t\cdots e_{t+r-1}=u\}-p_r(u)T\Bigr|
 \leq\delta T+M(T_0+r+S_{V_n}).
\]
Dividing by $T$ and using $M\leq T/l_{n+1}+2$, we obtain
\[
 \begin{gathered}
 \Bigl|\frac1T\#\{s<t\leq s+T:e_t\cdots e_{t+r-1}=u\}-p_r(u)\Bigr|
 \leq\delta+\frac MT(T_0+r+S_{V_n})\\
 \leq\delta+\frac{T_0+r}{l_{n+1}}+\frac{S_{V_n}}{l_{n+1}}
 +\frac{2(T_0+r+S_{V_n})}T.
 \end{gathered}
\]
Since the last bound is independent of $s$, we take the supremum over
$s\geq0$ and then the upper limit as $T\to\infty$.
By \eqref{eq:worddensity}, letting $n\to\infty$ and then $\delta\to0^+$
gives \eqref{eq:banach} for $\mathbf z=\mathbf e$.

Thus $(Z,\sigma)$ is uniquely ergodic by \cite[Proposition~7.2.10]{FM2010}.
Let $\eta$ be its invariant probability measure.
Since $[u]_Z$ is clopen, \cite[Proposition~7.2.9]{FM2010} applied to
$\one_{[u]_Z}$ at $\mathbf e$ and \eqref{eq:banach} with $\mathbf z=\mathbf e$
and $s=0$ give
\[
 \eta([u]_Z)
 =\lim_{T\to\infty}\frac1T\sum_{j=0}^{T-1}\one_{[u]_Z}(\sigma^j\mathbf e)
 =\lim_{T\to\infty}\frac1T\#\{1\leq t\leq T:e_t\cdots e_{t+r-1}=u\}
 =p_r(u).
\]

Suppose now that $\mathbf w$ is uniformly recurrent.
By \eqref{eq:word}, $\mathsf W_n$ is a common prefix of
$\sigma^{S_{V_n}}\mathbf e$ and $\mathbf w$.
Since $|\mathsf W_n|\geq L_n\to\infty$, we have
$\sigma^{S_{V_n}}\mathbf e\to\mathbf w$ as $n\to\infty$, so $\mathbf w\in Z$.
The orbit closure of $\mathbf w$ is minimal by \cite[Proposition~7.1.5]{FM2010}.
It therefore carries an invariant probability measure with full support,
which must be $\eta$ by unique ergodicity of $(Z,\sigma)$.
\end{proof}

Let $f=f_\lambda$ be a realization of $Q$ given by Theorem~\ref{thm:HKframe}.
Let $\mathcal O^-(c)=\bigcup_{j\geq0}f^{-j}\{c\}$ be the backward orbit of $c$.
Define the itinerary map $\iota:I\setminus\mathcal O^-(c)\to\{0,1\}^{\mathbb N}$ by
\[
 \iota(x)=\bigl(\one_{\{f^{j-1}(x)>c\}}\bigr)_{j\geq1}.
\]
Since $c$ is nonperiodic, $v\notin\mathcal O^-(c)$.
By definition, $\iota(v)=\mathbf e$ and $\iota\circ f=\sigma\circ\iota$
on $I\setminus\mathcal O^-(c)$. The map $\iota$ is continuous and injective
by~\cite[Chapter~II, Section~3]{dMvS1993} and absence of wandering intervals~\cite{OS2025}.
Since $P=\omega(c)=\omega(v)$ and $\iota(f^j(v))=\sigma^j\mathbf e$ for $j\geq0$,
continuity of $\iota$ gives $\iota(P\setminus\mathcal O^-(c))\subseteq Z$.

\begin{proposition}\label{prop:HKunique}
Assume the hypotheses of Lemma~\ref{lem:windows} and let $\eta$ be the unique
$\sigma$-invariant probability measure on $Z$. Suppose that the prefix
$\mathsf E_1=e_1\cdots e_{S_{U_1}}$ of $\mathbf e$ does not occur in $\mathbf w$.
\begin{enumerate}
\item\label{item:HK-unique}
There exists a unique $f$-invariant probability measure $\mu$ on $P$,
and $c\notin\supp\mu$. Thus $f$ satisfies conditions
\textup{(3)} and \textup{(4)} of Theorem~\ref{thm:main}.
\item\label{item:HK-support}
Let $K=\supp\mu$. Then $P$ is a nonminimal Cantor set and $K\subsetneq P$.
\item\label{item:HK-conjugacy}
The restriction $f|_K$ is topologically conjugate to $\sigma|_{\supp\eta}$
via $\iota$.
\end{enumerate}
\end{proposition}

\begin{proof}
\ref{item:HK-unique} Since $P$ is compact and invariant, $\Mf(P)\ne\varnothing$.
Let $\mu\in\Mf(P)$. The sets $f^{-j}\{c\}$, $j\geq0$, are pairwise
disjoint since $c$ is nonperiodic, and have equal $\mu$-measure by invariance.
Hence $\mu(\mathcal O^-(c))=0$. It follows that $\iota_*\mu$ is a
$\sigma$-invariant probability measure on $Z$. By Lemma~\ref{lem:windows},
$\iota_*\mu=\eta$. Since $\mu(\mathcal O^-(c))=0$ and $\iota$ is injective
on $P\setminus\mathcal O^-(c)$, $\mu$ is uniquely determined by $\eta$.

Let $K=\supp\mu$. Since $\mathsf E_1$ does not occur in $\mathbf w$, its frequency
is zero. Thus Lemma~\ref{lem:windows} and $\iota_*\mu=\eta$ give
\[
 0=p_{|\mathsf E_1|}(\mathsf E_1)=\eta([\mathsf E_1]_Z)=\mu(\iota^{-1}([\mathsf E_1]_Z)).
\]
Since $\iota(v)=\mathbf e\in[\mathsf E_1]_Z$, continuity at $v$ gives a neighbourhood
$V$ of $v$ with $V\cap(P\setminus\mathcal O^-(c))\subseteq\iota^{-1}([\mathsf E_1]_Z)$.
As $\mu(P\setminus\mathcal O^-(c))=1$, we have $\mu(V)=0$, so $v\notin K$.
Now $f(c)=v$ and $f(K)=K$ imply $c\notin K$.

\ref{item:HK-support} Since $c$ is recurrent and nonperiodic, $P=\omega(c)$
is perfect. By \ref{item:HK-unique}, $c\in P\setminus K$.
Hence $K$ is a proper closed invariant subset of $P$, so $P$ is nonminimal.

Since $c$ is accumulated by periodic points~\cite[Chapter~V, proof of Theorem~1.1]{dMvS1993},
$P\subseteq\overline{\operatorname{Per}(f)}$, where $\operatorname{Per}(f)$ denotes
the set of periodic points of $f$. By \ref{item:HK-unique}, $P$ contains at most
one periodic orbit and hence no nondegenerate interval. Thus $P$ is a Cantor set.

\ref{item:HK-conjugacy} Since $f(K)=K$ and $c\notin K$, we have
$K\cap\mathcal O^-(c)=\varnothing$. As $\iota$ is continuous on the compact
set $K=\supp\mu$, the identity $\iota_*\mu=\eta$ gives $\iota(K)=\supp\eta$.
The continuous bijection $\iota|_K:K\to\supp\eta$ is therefore a homeomorphism.
The conjugacy follows from $\iota\circ f=\sigma\circ\iota$ on $K$.
\end{proof}

\subsection{Examples}

We prove part~\textup{(1)} of Theorem~\ref{thm:examples} in
Subsection~\ref{sec:HKperiodic} and part~\textup{(2)} in Subsection~\ref{sec:HKcantor}.

To apply Proposition~\ref{prop:HKunique}, we need to verify that
$\mathsf E_1=10^{U_1}$ does not occur in $\mathbf w$.
In \eqref{eq:Q}, $\mathbf a$ is required to contain no block $0^{U_1-1}$,
and by \eqref{eq:theta} the same holds for $\mathbf w$.

By Proposition~\ref{prop:kneading}\ref{item:bruin-renorm}, all the maps
constructed below are non-renormalizable since $Q(2)=0$ and $Q(j)\leq1$
for infinitely many $j$.

\subsubsection{Repelling periodic orbits}\label{sec:HKperiodic}

Suppose that $\mathbf w$ is periodic under $\sigma$ with least period $q\geq1$.
Then $\mathbf w$ is uniformly recurrent and has uniform word frequencies given by
\[
 p_r(u)=\frac1q\#\{1\leq j\leq q:w_j\cdots w_{j+r-1}=u\}
\]
for every $r\geq1$ and $u\in\{0,1\}^r$.
By Lemma~\ref{lem:windows} and Proposition~\ref{prop:HKunique},
$f$ satisfies conditions \textup{(3)} and \textup{(4)} of Theorem~\ref{thm:main} and
\[
 \iota(K)=\supp\eta=\{\sigma^j\mathbf w:0\leq j<q\}.
\]
By conjugacy, $K$ is a periodic orbit of least period $q$. It is repelling
since $f\in\mathscr U$, and invariance gives $\mu(\{x\})=1/q$ for every $x\in K$.

\smallskip
\noindent\emph{Example for period $1$.} Take $\mathbf a=1^\infty$. Then $\mathbf w=\vartheta(\mathbf a)=1^\infty$.
Hence $K=\{p\}$ for a repelling fixed point $p>c$ and $\mu=\delta_p$.
For the corresponding example in the quadratic family, see \cite[Remark~1(2)]{HK1990}.

\smallskip
\noindent\emph{Examples for periods $q\geq3$.} Choose a frame $\mathscr F$ as in Theorem~\ref{thm:HKframe} with
$U_1\geq\max\{4,q\}$. Take
\[
 \mathbf a=(1\,0^{q-2})^\infty,\ \mathbf w=\vartheta(\mathbf a)=(11\,0^{q-2})^\infty.
\]
Since $q-2\leq U_1-2$, $\mathbf a$ contains no block $0^{U_1-1}$.
The word $11$ starts exactly at positions $1+jq$, $j\geq0$, so $\mathbf w$
has least period $q$. Hence $K$ is a repelling periodic orbit of least period $q$ and
\[
 \mu=\frac1q\sum_{x\in K}\delta_x.
\]

\smallskip
\noindent\emph{Example for period $2$.} Both binary sequences of least period two contain
$010$, which by \eqref{eq:theta} cannot occur in the image of any binary
sequence under $\vartheta$. We therefore take $\mathbf a=(20)^\infty$
in the last case of \eqref{eq:Q}, so that
\begin{equation}\label{eq:doublingQ}
 Q(V_n+j)=a_j=
 \begin{cases}
 2,& j\text{ odd},\\
 0,& j\text{ even},
 \end{cases}
 \ 1\leq j\leq L_n,\ n\geq1.
\end{equation}

For this construction, we extend the morphism in \eqref{eq:theta} to
$\vartheta:\{0,1,2\}^*\to\{0,1\}^*$ by setting $\vartheta(2)=101$.
For $\mathbf u=u_1u_2\cdots\in\{0,1,2\}^{\mathbb N}$, put
$\vartheta(\mathbf u)=\vartheta(u_1)\vartheta(u_2)\cdots$.
Thus, for $\mathbf a=(20)^\infty$,
\[
 \mathbf w=\vartheta(\mathbf a)=(1010)^\infty=(10)^\infty,\ 
 \mathsf W_n=\vartheta(a_1\cdots a_{L_n})=
 \begin{cases}
 (1010)^m,&L_n=2m,\\
 (1010)^m101,&L_n=2m+1.
 \end{cases}
\]

\begin{lemma}
The modified $Q$ belongs to $\mathscr S(\mathscr F)$.
The realization $f$ given by Theorem~\ref{thm:HKframe} satisfies conditions \textup{(1)--(4)} of
Theorem~\ref{thm:main} with $K$ a repelling orbit of least period two.
\end{lemma}

\begin{proof}
Clearly $Q(k)<k$ for $k\geq1$. For $1\leq k\leq U_1$, \eqref{eq:admissibility}
holds as in the proof of Lemma~\ref{lem:admissibleQ}.
For $k>U_1$, $Q(k)\in\{0,2,U_1,U_2,\ldots\}$, so $Q(Q(k))\in\{0,2\}$.
Since $U_1\geq4$ and $(Q(j))_{j>U_1}$ contains no block $00$, we have
\[
 Q(Q(Q(k))+j)=0\ \ (j=1,2),\ \ 
 \max\{Q(k+1),Q(k+2)\}>0.
\]
Thus $Q$ satisfies \eqref{eq:admissibility} and is admissible. Also $Q(U_{n+1})\leq2<U_n$,
so \eqref{eq:skeleton} holds and $Q\in\mathscr S(\mathscr F)$.
By Theorem~\ref{thm:HKframe}, $f$ belongs to $\mathscr U$ and satisfies
\textup{(1)} and \textup{(2)} of Theorem~\ref{thm:main}.

Let $\mathbf e$ be the kneading invariant of $f$.
Note that $S_2=3$ and $e_1e_2e_3=100$.
For $k=V_n+j$ with $1\leq j\leq L_n$, \eqref{eq:doublingQ} gives
\[
 e_{S_{k-1}+1}\cdots e_{S_k}=(e_1\cdots e_{S_{Q(k)}})'=
 \begin{cases}
 (100)'=101=\vartheta(2),&j\text{ odd},\\
 (1)'=0=\vartheta(0),&j\text{ even}.
 \end{cases}
\]
As $Q(k)=U_n$ for $U_n<k\leq V_n$, we obtain
\[
 \begin{aligned}
 e_{S_{U_n}+1}\cdots e_{S_{V_n}}&=(\mathsf E'_n)^{V_n-U_n},\\
 e_{S_{V_n}+1}\cdots e_{S_{U_{n+1}}}
 &=\vartheta(a_1)\cdots\vartheta(a_{L_n})=\mathsf W_n.
 \end{aligned}
\]
Thus \eqref{eq:word} holds and $\mathsf W_n$ is a prefix of $\mathbf w$
of length at least $L_n$.
The proofs of Lemma~\ref{lem:windows} and Proposition~\ref{prop:HKunique}
apply without change.

The word $\mathbf w=(10)^\infty$ has least period two and does not contain
$\mathsf E_1=10^{U_1}$. By the argument at the beginning of this subsection,
$f$ satisfies conditions \textup{(3)} and \textup{(4)} of Theorem~\ref{thm:main}.
Moreover, $K=\{p,f(p)\}$ is a repelling orbit of least period two and
$\mu=\frac12(\delta_p+\delta_{f(p)})$.
\end{proof}

\subsubsection{A minimal uniformly expanding Cantor set}\label{sec:HKcantor}

Let $\alpha=(\sqrt5-1)/2$ and $x=1/2$. Define the Sturmian sequence
$\mathbf s=s_1s_2\cdots$ by
\[
 s_j=\one_{[1-\alpha,1)}\bigl(\{x+(j-1)\alpha\}\bigr),\ j\geq1,
\]
where $\{y\}=y-\lfloor y\rfloor$ denotes the fractional part of $y$, see \cite{Jenkinson2008}.
Define the morphism $\gamma:\{0,1\}^*\to\{0,1\}^*$ by
\begin{equation}\label{eq:sturmian-coding}
 \gamma(0)=10, \ \gamma(1)=100.
\end{equation}
For $\mathbf u=u_1u_2\cdots\in\{0,1\}^{\mathbb N}$, define
$\gamma(\mathbf u)=\gamma(u_1)\gamma(u_2)\cdots$.
Take $\mathbf a=\gamma(\mathbf s)$. Then
\[
 \begin{array}{r@{\;}*{10}{c@{\;}}l}
 \mathbf s= & 1   & 0  & 1   & 0  & 1   & 1   & 0  & 1   & 1   & 0  & \cdots \\
 \mathbf a= & 100 & 10 & 100 & 10 & 100 & 100 & 10 & 100 & 100 & 10 & \cdots .
 \end{array}
\]
By \eqref{eq:sturmian-coding}, $\mathbf a=\gamma(\mathbf s)$ starts with $1$
and has at most two consecutive zeros. Since $U_1\geq4$, it contains no
block $0^{U_1-1}$. Thus we may define $Q$ by \eqref{eq:Q}.

Recall the morphism $\vartheta$ defined in \eqref{eq:theta} and put
$\widehat\gamma=\vartheta\circ\gamma$. By \eqref{eq:sturmian-coding},
\[
 \widehat\gamma(0)=110,\ \widehat\gamma(1)=1100,\
 \mathbf w=\vartheta(\mathbf a)=\widehat\gamma(\mathbf s).
\]
Let $X_\alpha=\overline{\{\sigma^j\mathbf w:j\geq0\}}$.

\begin{lemma}\label{lem:coded-sturmian}
The system $(X_\alpha,\sigma)$ is minimal, uniquely ergodic, and
aperiodic. $X_\alpha$ is a Cantor subset of $\{0,1\}^{\mathbb N}$.
\end{lemma}

\begin{proof}
Since the Sturmian sequence $\mathbf s$ is uniformly recurrent, so is
$\mathbf w=\widehat\gamma(\mathbf s)$. Moreover,
\[
 \widehat\gamma(01)=1101100\ne1100110=\widehat\gamma(10).
\]
Thus $\mathbf w$ is quasi-Sturmian by \cite[Proposition~2.2]{DL2003}
and hence is not eventually periodic. In particular, $X_\alpha$ is infinite.
The two-sided subshift generated by $\mathbf w$ is strictly ergodic,
see \cite[Section~2]{DL2003}.
By the natural projection, $(X_\alpha,\sigma)$ is also strictly ergodic.
An infinite minimal subshift is a Cantor set without periodic points.
\end{proof}

\begin{lemma}
The map $f$ chosen for $\mathbf a=\gamma(\mathbf s)$ satisfies
conditions \textup{(1)--(4)} of Theorem~\ref{thm:main}. Moreover, $K=\supp\mu$ is a
minimal uniquely ergodic uniformly expanding Cantor set and $\mu$ is nonatomic.
\end{lemma}

\begin{proof}
By Lemma~\ref{lem:admissibleQ} and Theorem~\ref{thm:HKframe}, $f\in\mathscr U$
satisfies conditions \textup{(1)} and \textup{(2)} of Theorem~\ref{thm:main}.

By Lemma~\ref{lem:coded-sturmian}, $(X_\alpha,\sigma)$ is minimal and uniquely ergodic.
Hence $\mathbf w$ is uniformly recurrent and has uniform word frequencies~\cite[Propositions~7.1.5 and 7.2.10]{FM2010}.
Proposition~\ref{prop:HKunique}\ref{item:HK-unique} now gives conditions
\textup{(3)} and \textup{(4)} of Theorem~\ref{thm:main}.

Lemma~\ref{lem:windows} gives $\supp\eta=X_\alpha$.
By Proposition~\ref{prop:HKunique}\ref{item:HK-conjugacy}, $\iota$ conjugates
$f|_K$ to $\sigma|_{X_\alpha}$. Thus $K$ is a minimal uniquely ergodic
Cantor set without periodic points.
In particular, $\mu$ is nonatomic.
Since $K$ contains neither critical nor periodic points, it is uniformly
expanding by Ma\~n\'e's theorem~\cite{Mane1985}.
\end{proof} 

\subsection*{AI Declaration}
The author used Codex (OpenAI, models GPT-6 Astra and GPT-6.3 Astra)
to assist with manuscript preparation, language editing, notation and
proof checks, and reference searches.
In particular, GPT helped develop the block decomposition and counting
estimates used in Lemma~\ref{lem:windows} to show that $\mathbf e$ inherits
the uniform word frequencies of $\mathbf w$.
For the Cantor set example in Subsection~\ref{sec:HKcantor}, GPT suggested
using a Sturmian sequence with the substitution $0\mapsto110$, $1\mapsto1100$.
All mathematical arguments and cited references were independently checked
by the author, who takes full responsibility for the content of the paper.

\bigskip
\needspace{4\baselineskip}
{\small\raggedright
\noindent School of Mathematics and Statistics, Zhengzhou University,\\
Zhengzhou 450001, CHINA\par
\noindent E-mail: \href{mailto:jihymath@zzu.edu.cn}{jihymath@zzu.edu.cn}\par
}
\end{document}